\documentclass{amsart}
\usepackage{graphicx} 
\usepackage{standalone} 
\usepackage{import}
\usepackage[T1]{fontenc} 
\usepackage{amsmath,amssymb,mathtools} 
\usepackage{amsthm}
\usepackage{thmtools} 
\usepackage{xcolor} 
\usepackage{nicefrac}
\usepackage{tikz-cd}
\usepackage{float} 
\usepackage{caption} 
\usepackage[
margin=1in,        
footskip=0.25in    
]{geometry}

\usepackage[inner
,final
]{showlabels}

\usepackage[colorlinks=true,citecolor=green!40!black,linkcolor=blue!70!black,urlcolor=blue!70!black
]{hyperref}
\usepackage{aliascnt}
\usepackage{cleveref}
\usepackage{enumitem}

\usepackage[
backend=biber,
style=alphabetic,
backref=true,
doi=false,      
isbn=false,     
url=false,      
eprint=false,   
giveninits=false,
maxbibnames=99
]{biblatex}

\DeclareNameAlias{author}{given-family}
\DeclareNameAlias{editor}{given-family}

\DeclareFieldFormat[article]{title}{\mkbibemph{#1}}
\DeclareFieldFormat[incollection]{title}{\mkbibemph{#1}}
\DeclareFieldFormat[book]{title}{#1}

\DeclareFieldFormat[article]{journaltitle}{#1}
\DeclareFieldFormat[article]{volume}{\mkbibbold{#1}}
\DeclareFieldFormat[article]{number}{#1}
\DeclareFieldFormat[article]{pages}{#1}

\DeclareSourcemap{%
\maps[datatype=bibtex]{%
\map{%
\step[fieldsource=mrnumber, fieldtarget=usera]
}
}
}

\DeclareFieldFormat{usera}{%
\iffieldundef{usera}
{}
{\href{https://mathscinet.ams.org/mathscinet/article?mr=#1}{MR\texttt{#1}}}%
}

\renewbibmacro*{journal+issuetitle}{%
\usebibmacro{journal}%
\setunit*{\addcomma\space}%
\printfield{volume}%
\setunit*{\addcolon}%
\printfield{number}%
\setunit{\addspace}%
\printtext[parens]{\printdate}%
}

\renewbibmacro*{note+pages}{%
\setunit{\addcomma\space}%
\printfield{pages}
}

\usepackage{xpatch}

\xpretobibmacro{pageref}{%
\iffieldundef{usera}
{}
{\setunit{\addperiod\space}\printfield{usera}\setunit{\space}}%
}{}{}

\renewbibmacro{in:}{%
\ifentrytype{article}
{}
{\printtext{\bibstring{in}\intitlepunct}}%
}

\DefineBibliographyStrings{english}{%
byeditor = {Edited by},
}

\AtEveryBibitem{%
\ifentrytype{book}{\clearfield{pages}\clearfield{pagetotal}}{}%
\ifentrytype{collection}{\clearfield{pages}\clearfield{pagetotal}}{}%
\ifentrytype{inbook}{\clearfield{pages}\clearfield{pagetotal}}{}%
}

\DeclareFieldFormat{edition}{%
\ifinteger{#1}
{\mkbibordedition{#1}~ed\adddot}
{#1~ed\adddot}%
}

\DeclareFieldFormat[misc]{eprint:arxiv}{%
arXiv\addcolon\allowbreak\hspace{0pt}#1%
}
\DeclareFieldFormat[misc]{url}{\url{#1}}

\DeclareBibliographyDriver{misc}{%
\usebibmacro{bibindex}%
\usebibmacro{begentry}%
\printnames{author}%
\setunit{\addperiod\space}%
\printfield{title}%
\setunit{\addperiod\space}%
\printfield{note}
\setunit{\addperiod\space}%
\iffieldundef{eprint}
{%
\iffieldundef{url}
{}
{\printfield{url}}%
}
{%
{\printtext[parens]\printdate}
\setunit{\addspace}%
\printfield[eprint:arxiv]{eprint}
}
\usebibmacro{pageref}%
\usebibmacro{finentry}%
}

\DeclareFieldFormat[thesis,phdthesis,mastersthesis]{title}{\mkbibitalic{#1}}

\makeatletter
\renewcommand\section{%
  \@startsection{section}{1}\z@
  {.7\linespacing \@plus \linespacing}
  {.5\linespacing}{\normalfont\bfseries\scshape\centering}%
}

\makeatother

\declaretheoremstyle[
  headfont=\bfseries,
  bodyfont=\itshape,
]{plainstyle}

\declaretheoremstyle[
  headfont=\bfseries,
  bodyfont=\normalfont,
]{defstyle}

\declaretheorem[
  style=plainstyle,
  numberwithin=section,
  name=Theorem
]{thm}

\declaretheorem[sibling=thm, style=plainstyle, name=Proposition]{prop}
\declaretheorem[sibling=thm, style=plainstyle, name=Lemma]{lem}

\declaretheorem[sibling=thm, style=plainstyle, name=Corollary]{cor}

\declaretheorem[sibling=thm, style=defstyle, name=Remark]{rmk}
\declaretheorem[sibling=thm, style=defstyle, name=Example]{ex}

\declaretheorem[name=Claim,style=plainstyle]{claim}
\declaretheorem[name=Case,style=defstyle]{case}
\declaretheorem[numbered=no, name=Claim]{claim*}
\declaretheorem[numbered=no, name=Problem]{problem*}
\declaretheorem[name=Problem,style=defstyle]{problem}

\newenvironment{claimspec}[1]
{%
  \refstepcounter{claim}
  \renewcommand{\theclaim}{#1}
  \begin{claim}%
}
{%
  \end{claim}%
}

\crefname{thm}{theorem}{theorems}
\Crefname{thm}{Theorem}{Theorems}

\crefname{prop}{proposition}{propositions}
\Crefname{prop}{Proposition}{Propositions}

\crefname{lem}{lemma}{lemmas}
\Crefname{lem}{Lemma}{Lemmas}

\crefname{fact}{fact}{facts}
\Crefname{fact}{Fact}{Facts}

\crefname{cor}{corollary}{corollaries}
\Crefname{cor}{Corollary}{Corollaries}

\crefname{conj}{conjecture}{conjectures}
\Crefname{conj}{Conjecture}{Conjectures}

\crefname{defn}{definition}{definitions}
\Crefname{defn}{Definition}{Definitions}

\crefname{rmk}{remark}{remarks}
\Crefname{rmk}{Remark}{Remarks}

\crefname{ex}{example}{examples}
\Crefname{ex}{Example}{Examples}

\crefname{exer}{exercise}{exercises}
\Crefname{exer}{Exercise}{Exercises}

\crefname{quest}{question}{questions}
\Crefname{quest}{Question}{Questions}

\crefname{claim}{claim}{claims}
\Crefname{claim}{Claim}{Claims}

\crefname{case}{case}{cases}
\Crefname{case}{Case}{Cases}

\crefname{problem}{problem}{problems}
\Crefname{problem}{Problem}{Problems}

\DeclareMathOperator{\Id}{Id}

\DeclareMathOperator{\Mod}{Mod}
\DeclareMathOperator{\supp}{supp}

\DeclareMathOperator{\myspan}{span}
\DeclareMathOperator{\SL}{SL}

\DeclareMathOperator{\area}{area}

\DeclareMathOperator{\Leb}{Leb}
\DeclareMathOperator{\Stab}{Stab}
\DeclareMathOperator{\Ker}{Ker}
\DeclareMathOperator{\Res}{Res}

\newcommand{\justhol}{\operatorname{hol}}
\newcommand{\hol}[2]{\operatorname{hol}_{#1}(#2)} 
\newcommand{\holx}[2]{\operatorname{hol}^{(x)}_{#1}(#2)}
 \newcommand{\formx}[1]{\operatorname{hol}^{(x)}_{#1}} 
\newcommand{\holy}[2]{\operatorname{hol}^{(y)}_{#1}(#2)} 
\newcommand{\formy}[1]{\operatorname{hol}^{(y)}_{#1}} 
\newcommand{\dev}[2]{\operatorname{dev}(#1,#2)} 
\newcommand{\devmap}{\operatorname{dev}} 
\newcommand{\balT}[1]{\mathcal{T}^{(0)}_{#1}} 
\newcommand{\rmd}{\mathop{}\!\mathrm{d}} 
\newcommand{\trem}{\operatorname{trem}}
\newcommand{\SU}{\mathcal{SU}}
\newcommand{\Rel}{\operatorname{Rel}}

\newcommand{\Z}{\mathbb{Z}}
\newcommand{\R}{\mathbb{R}}
\newcommand{\bbQ}{\mathbb{Q}}

\newcommand{\bbC}{\mathbb{C}}
\newcommand{\bbT}{\mathbb{T}}

\newcommand{\cA}{\mathcal{A}}

\newcommand{\cC}{\mathcal{C}}

\newcommand{\cE}{\mathcal{E}}
\newcommand{\cF}{\mathcal{F}}

\newcommand{\cH}{\mathcal{H}}

\newcommand{\cM}{\mathcal{M}}

\newcommand{\cR}{\mathcal{R}}
\newcommand{\cS}{\mathcal{S}}
\newcommand{\cT}{\mathcal{T}}

\newcommand{\frR}{\mathfrak{R}}

\newcommand{\eps}{\varepsilon}

\newcommand{\norm}[1]{\left\lVert #1\right\rVert}

\newcounter{COMMENTS}

\makeatletter
\def\firsttwoletters#1#2\@nil{%
  \uppercase{#1}%
  \ifx\relax#2\relax
  \else
    \uppercase{\expandafter\@firstoftwo\expandafter{\expandafter\@car\string#2\@nil}}%
  \fi
}

\newcommand{\newComment}[3]{%
  \expandafter\newcommand\csname #1\endcsname[1]{
    \textbf{%
      \color{#3}(\firsttwoletters#2\@nil\theCOMMENTS)%
    }%
    \marginpar{\scriptsize\raggedright\textbf{%
      {\color{#3}(\expandafter\uppercase\expandafter{\firsttwoletters#2\@nil}\theCOMMENTS)#1: 
      }} ##1}%
    \stepcounter{COMMENTS}%
  }%
  \expandafter\newcommand\csname #2\endcsname[1]{{\color{#3} ##1}}
}
\makeatother

\newComment{Carlos}{co}{blue}
\let\oldtocsection=\tocsection

\let\oldtocsubsection=\tocsubsection

\let\oldtocsubsubsection=\tocsubsubsection

\renewcommand{\tocsection}[2]{\hspace{0em}\oldtocsection{#1}{#2}}
\renewcommand{\tocsubsection}[2]{\hspace{1em}\oldtocsubsection{#1}{#2}}
\renewcommand{\tocsubsubsection}[2]{\hspace{2em}\oldtocsubsubsection{#1}{#2}}

\title{Orbit Closures and Invariant Measures for the Real {Rel} Flow in Genus Two}

\author{Carlos Ospina}

\address{School of Mathematical Sciences, Tel Aviv University, Tel Aviv, Israel}

\email{ospina.math@icloud.com}

\date{May 2026}

\begin{document}

\begin{abstract}
The dynamics of the real Rel flow are partially understood from both the topological and measure-theoretic perspectives. In this work, we use the interaction between the real Rel flow and tremor deformations to construct examples of orbit closures and invariant measures. In the stratum of genus-$2$ translation surfaces with two singularities, we show that there exist real Rel orbit closures with no affine structure, as well as ergodic invariant measures for the real Rel flow with generic trajectories lying outside their supports.
\end{abstract}

\maketitle

\setcounter{tocdepth}{2}
\tableofcontents

\section{Introduction}
\label{sec:introduction}
This paper considers the stratum $\cH(1,1)$, which consists of area-$1$ translation surfaces of genus $2$ with two distinguished singularities.
We study the dynamics of real Rel trajectories. That is, given $M \in \cH(1,1)$, there is a family of surfaces
\[
\Rel_t M  \in \cH(1,1)
\]
obtained by a surgery on $M$ in which the first singularity is fixed and the second singularity is displaced in the horizontal direction, without affecting the geometry away from the singularities. We give a precise definition in \Cref{sec:rel_definitions}.

We address two types of problems. 
\begin{problem}\label{problem:1}
What can be said about the orbit closures for a given $M \in \cH(1,1)$? More precisely, can we describe the sets
\[
\overline{
\left\{
\Rel_t M : t \ge 0
\right\}
}\,?
\]
\end{problem}
In \Cref{thm:1:problem:1}, we provide an explicit description of a family of real Rel orbit closures. In particular, we construct examples of orbit closures that are neither modular fibers nor $\SL(2,\R)$-invariant.

Define a family of probability measures $\eta_t^M$ by
\[
\int f \, \rmd \eta_t^M := \frac{1}{t} \int_0^t f(\Rel_s M)\, \rmd s.
\]

\begin{problem}\label{problem:2}
What can be said about the accumulation points of the family of measures $\{\eta_t^M : t \ge 0\}$ as $t \to \infty$ with respect to the weak-$\ast$ topology?
\end{problem}
In \Cref{thm:2:problem:2}, we establish the convergence of these measures for a family of real Rel trajectories. In particular, we construct examples of trajectories that equidistribute with respect to an ergodic invariant probability measure whose support does not contain the trajectory itself.
\subsection{Context and motivation}

The real Rel flow is defined on strata of translation surfaces with at least two singularities. It is a one-dimensional subfoliation of the Rel foliation, which has appeared in the literature under various names, including the isoperiodic, kernel and absolute period foliations; see, for example, \cite{BainbridgeSmillieWeiss2022,CalsamigliaDeroinFrancaviglia2023,Hamenstadt2018,McMullen2007II,McMullen2013II,McMullen2014,MinskyWeiss2015,Winsor2026} and the references therein.

The real Rel flow provides a class of trajectories that are transverse to the $\SL(2,\R)$-action. While the $\SL(2,\R)$-action has been extensively studied and exhibits strong rigidity properties, much less is understood about the dynamics within Rel leaves. In particular, orbit closures and invariant measures for real Rel trajectories can display a wide range of behaviors, ranging from periodic trajectories to equidistribution phenomena.
Understanding these trajectories is closely related to the classification of orbit closures and invariant measures for the horocycle flow \cite{BainbridgeSmillieWeiss2022,CaltaWortman2010}. The questions posed in \Cref{problem:1,problem:2} can be viewed as Rel analogs of classical problems for homogeneous flows, but in a setting where the dynamics are not governed by a group action.

\subsection{Statement of results}

Our first main result provides a new answer to \Cref{problem:1}. It is known that there exist both closed and dense trajectories in every stratum, as well as in certain $\SL(2,\R)$-orbit closures; see, for instance, \cite{ChaikaWeiss2024, HooperWeiss2018, Winsor2022}. 
Our examples show that there are real Rel orbit closures that do not carry an obvious flat structure and are not invariant under the $\SL(2,\R)$-action. In particular, they are neither dense in $\cH(1,1)$ nor contained in any $\SL(2,\R)$-orbit closure.

Before stating the result, we introduce some notation. Let $\cH^{(a)}(0)$ denote the space of area-$a$ flat tori with one marked point. For $T\in\cH^{(1/2)}(0)$, let $\cE(T)\subset\cH(1,1)$ be the locus of translation surfaces that are double covers of $T$ branched over two points. These are examples of modular fibers $\cF_d(T)$ with $d=2$.

For a translation surface $M$, we write $\trem_\beta M$ for the tremor deformation of $M$ in the direction of a foliation cocycle $\beta\in\cT_M$, where $\cT_M$ denotes the space of foliation cocycles on $M$ introduced in \cite{ChaikaSmillieWeiss2026} to study the action of the horocycle flow $u_s$. The subspace of balanced foliation cocycles is denoted by $\balT{M}$ and consists of those $\beta\in\cT_M$ having zero signed mass, namely $L_M(\beta)=0$. We also write $|L|_M(\beta)$ for the total variation of $\beta$, which is a quantity describing the amount of deformation.

\begin{thm}\label{thm:1:problem:1}
Let $M \in \cE(T)$ be a translation surface whose horizontal flow is minimal but not uniquely ergodic. Let $\beta \in \cT_M$ be a foliation cocycle. Then there exist $a' \ge 0$ and a modular fiber $\cE(T')$ such that
\begin{equation} \label{eq:rel_closures_sea_urchin}
\overline{
\left\{
\Rel_t \trem_\beta M : t \in \R
\right\}
}
=
\left\{
\trem_{\beta'} M' : M' \in \cE(T'),\ \beta' \in \balT{M'},\ |L|_{M'}(\beta') \le a'
\right\}.
\end{equation}
The foliation cocycle $\beta$ can be chosen so that the resulting orbit closure is neither equal to $\cE(T')$ nor $\SL(2,\R)$-invariant.
\end{thm}
The proof of this theorem is presented in \Cref{sec:proof:thm:1:problem:1}. All the terminology appearing in the statement is defined in \Cref{sec:translation_surfaces_basics,sec:rel_definitions,sec:tremors}.

In \Cref{prop:main_orbit_result}, which is more general than \Cref{thm:1:problem:1}, we give a nearly complete classification of real Rel orbit closures for tremored surfaces in modular fibers with $d=2$.
In \cite[Theorem~1.8]{ChaikaSmillieWeiss2026}, the authors show that for every $a>0$, there exist
\[
M \in \cE := \bigcup_{T \in \cH^{(1/2)}} \cE(T) \quad \text{and} \quad \beta \in \cT_M,
\]
 such that
\[
\overline{\{u_s \trem_\beta M : s \in \R\}}
=
\left\{
\trem_{\beta'} M' : M' \in \cE,\ \beta' \in \cT_{M'},\ |L|_{M'}(\beta') \le a
\right\}
=:\cS\cF_{\le a}.
\]
Their proof is non-constructive and uses the Baire category theorem to establish the existence of such surfaces.
In contrast, \Cref{prop:main_orbit_result} (and \Cref{thm:1:problem:1}) shows that the real Rel orbit closure of a tremored surface is \emph{always} of the form given in \cref{eq:rel_closures_sea_urchin}.

\Cref{thm:1:problem:1} strengthens previous examples of orbit closures in that it is constructive and provides an explicit description of the real Rel orbit closure for any surface of the form $\trem_\beta M$, where $M \in \cE^{(m\text{-}nue)}(T) \neq \emptyset$.  \Cref{thm:1:problem:1} follows from \Cref{cor:proof:thm:1} where the corresponding torus $T'$ and constant $a'$ are explicitly identified; see \Cref{sec:proof:thm:1:problem:1}. The existence of tori $T$ for which $\cE^{(m\text{-}nue)}(T) \neq \emptyset$ is discussed in \Cref{sec:geom_interpretation}, following a result of W.~Veech \cite{Veech1969}; see \Cref{thm:nue_skew_prod}.
In \cite{HooperWeiss2018}, it was shown that there exists a real Rel trajectory that is defined for all times and diverges. 
This flexibility has also led to new phenomena and questions. For instance, it was shown in \cite{Carlos2025} that there exist real Rel trajectories which are neither recurrent nor divergent. 
In conclusion, \Cref{thm:1:problem:1} shows that, despite this flexibility, the real Rel flow admits a rich and explicitly describable family of orbit closures.

\medskip

The only previously known answers to \Cref{problem:2} arise from generic properties, via the ergodicity results of \cite{ChaikaWeiss2024}. In contrast, the second main result of this paper provides new, explicit and non-generic examples.
\begin{thm}\label{thm:2:problem:2}
Let $T \in \cH^{(1/d)}(0)$ be a torus with no horizontal closed geodesics and let $M \in \cF_d(T)$ be a translation surface whose real Rel trajectory is defined for all positive times. Then, for every $\beta \in \cT_{M}$, the weak-$*$ limit of the measures $\{\eta^{\trem_\beta M}_t\}$ exists and satisfies
\begin{equation} \label{eq:thm:1}
\eta^{\trem_\beta M}_t \longrightarrow \mu_{T'}, \quad \text{as }~t \longrightarrow \infty,
\end{equation}
where $\mu_{T'}$ is the probability measure supported on a modular fiber $\cF_d(T')$, for some torus $T'$ depending on $M$ and $\beta$. If $\beta \in \balT{M}$, then $T' = T$. 

If the horizontal flow on $M$ is not ergodic, $\beta$ can be chosen so the support of $\mu_{T'}$ does not contain the trajectory 
\[
\{\Rel_t\trem_{\beta}M : t \ge 0\}.
\]
\end{thm}
The proof of this theorem is presented in \Cref{sec:proof:thm:2:problem:2}.
The sets $\cF_d(T) \subset \cH(1,1)$, called modular fibers, consist of translation surfaces that are $d$-fold branched covers of a torus $T \in \cH^{(1/d)}(0)$; see \Cref{sec:measure_theoretical} for details. These fibers are leaves of the Rel foliation. 

The measure $\mu_T$ on $\cF_d(T)$ is natural in the sense that the Rel foliation induces a flat structure and this is the corresponding Lebesgue measure for the flat structure. By the work \cite{Schmoll2005}, modular fibers can be viewed as examples of Veech surfaces. The real Rel trajectories on $\cF_d(T)$ can therefore be interpreted as horizontal straight-line trajectories on a Veech surface. In particular, such trajectories (when defined for all times) are either periodic or dense. In the latter case, the trajectory equidistributes with respect to the unique invariant probability measure $\mu_T$.

The novelty of \Cref{thm:2:problem:2} lies in the fact that \emph{every} real Rel trajectory of a surface of the form $\trem_\beta M$ equidistributes to some invariant probability measure. Moreover, there exist surfaces $M \in \cF_d(T)$ and nonzero foliation cocycles $\beta \in \cT_M$ such that, for all $t \in \R$ and for every torus $T'$,
\[
\Rel_t \trem_\beta M \notin \cF_d(T').
\]
In particular, the trajectory equidistributes to a measure whose support does not contain the trajectory itself.

\Cref{thm:2:problem:2} is closely related to \cite[Theorem~1.3]{ChaikaSmillieWeiss2026}. In that result, the authors consider the space 
\[
\cE = \bigcup_{T \in \cH^{(1/2)}}\cF_2(T)
\]
and the unipotent flow $u_s$, whereas in our setting we replace $\cE$ by a fixed modular fiber $\cF_d(T)$ and $u_s$ by the real Rel flow $\Rel_t$. The set $\cE$ coincides with the locus of area-$1$ eigenforms of discriminant~$4$, see \cite{McMullen2007} for the definition of eigenforms of discriminant $D$.
The locus $\cE$ has been extensively studied due to its concrete
geometric description and rich dynamical behavior. For instance,
the Hausdorff dimension of the set of non-ergodic directions
has been studied in \cite{Cheung2003,CheungHubertMasur2011},
and the gap distribution of saddle connection directions
has been investigated in \cite{Sanchez2022}.
More generally, the sets
\[
\cM_d(1,1) := \bigcup_{T \in \cH^{(1/d)}(0)}\cF_d(T)
\]
are closed and $\SL(2,\R)$-invariant and each connected component supports an $\SL(2,\R)$-invariant ergodic probability measure $\mu$, see for instance the results in \cite{EskinMasurSchmoll2003}. The space $\cM_d(1,1)$ can be identified with the locus of area-$1$ eigenforms of discriminant~$d^2$, in the terminology of \cite{McMullen2007}.

\subsection{Ideas of the proofs}

To address \Cref{problem:1}, we begin by analyzing a class of skew products introduced in \cite{Veech1969}, where conditions for minimality and non-unique ergodicity are established. We relate these skew products to surfaces in $\cE(T)$ and use this connection to study the dynamics of real Rel trajectories.

A key ingredient in our approach is the \emph{area exchange mechanism}, which allows us to track the evolution of period coordinates along trajectories of the form $\Rel_t \trem_\beta M$. The ideas go back to unpublished work of Masur
and Smillie; see \cite{MasurTabachnikov2002} for a discussion
of the geometric criterion for non-ergodicity.
This technique was introduced in \cite{ChaikaSmillieWeiss2026} in the study of horocycle trajectories and was first applied to real Rel dynamics in \cite{Carlos2025}. Here, we develop it further to obtain more precise control and explicit calculations; see \Cref{sec:area_exchange_mechanism}. The main advantage of this approach is that it replaces non-constructive existence arguments with explicit and quantitative constructions.

For \Cref{problem:2}, a central new ingredient is \Cref{thm:unique_ergodicity_generic}, which asserts that for any torus $T$ with no horizontal closed geodesics, $\mu_T$-almost every surface $M \in \cF_d(T)$ has minimal and uniquely ergodic horizontal flow. This result is a crucial step in the proof of \Cref{thm:2:problem:2} (as well as \Cref{prop:generic_points_for_rel_trem_m}) and allows us to adapt the arguments of \cite[Theorem~1.3]{ChaikaSmillieWeiss2026} to our setting.
More generally, the $\SL(2,\R)$-invariant ergodic probability measure $\mu$ on $\cM_d(1,1)$ disintegrates along modular fibers $\cF_d(T)$. While minimality and unique ergodicity are $\mu$-generic, it does not follow that these properties hold with full measure with respect to $\mu_T$ for every torus $T$. Establishing this fiberwise statement is one of the main technical contributions of the paper.

\subsection{Organization of the paper}

In \Cref{sec:translation_surfaces_basics,sec:rel_definitions,sec:tremors},
we introduce the necessary background on translation surfaces,
the real Rel flow, and tremor deformations.
In \Cref{sec:measure_theoretical}, we study the equidistribution
of real Rel trajectories and prove \Cref{thm:2:problem:2}.
In \Cref{sec:orbit_closures}, we develop the area exchange
mechanism and use it to prove \Cref{thm:1:problem:1}. 

\subsection*{Acknowledgments}
The author thanks Jon Chaika and Barak Weiss for many helpful discussions and for their generous insights. The author also thanks Anthony Sanchez for his careful reading of an earlier version of the manuscript and for his valuable comments and suggestions.
This project was initiated as part of the author’s PhD thesis at the University of Utah and completed at Tel Aviv University. The author gratefully acknowledges support from the grants ISF 2021/24, ISF \#674/24, DMS-1452762 and 2055354.

\section{Preliminaries} \label{sec:translation_surfaces_basics}

For simplicity, we only cover the definitions for $\cH(1,1)$. But most of the following definitions  are considered in other strata. We follow the ideas from \cite{ChaikaSmillieWeiss2026,ChaikaWeiss2024,MinskyWeiss2015,BainbridgeSmillieWeiss2022,Masur_Athreya_Book} and the references therein.

\subsection{Translation atlas}
Throughout the paper, $S$ denotes a closed, connected, compact surface of genus $2$, and
\[
\Sigma=\{x_1,x_2\}\subset S
\]
denotes a pair of distinguished singularities.

A \emph{translation surface} of genus $2$ with two singularities of order $1$ is an equivalence class of translation atlases on $(S,\Sigma)$ under \emph{translation equivalence maps}. These are homeomorphisms of $S$ that fix $\Sigma$ pointwise and preserve the Euclidean structures induced by the atlases.
We write
\[
M=(S,\Sigma,\cA)
\]
for a translation surface, where $\cA$ denotes the corresponding equivalence class of translation atlases.

A straight-line segment in the translation charts with endpoints in $\Sigma$ and no singularities in its interior is called a \emph{saddle connection}. Straight-line segments are geodesics for the flat metric induced by the translation atlas.

We \emph{distinguish the singularities} $x_1$ and $x_2$ throughout. This convention allows the real Rel foliation to be realized as a flow. If the singularities are not distinguished, the corresponding object is a foliation whose leaves carry a local Euclidean structure, but there is no globally defined flow parameter.

Translation surfaces admit polygonal representations obtained by gluing parallel sides of polygons by translations. Conversely, every translation surface admits a polygonal representation arising from a Delaunay triangulation; see \cite{Masur_Athreya_Book}.

A translation surface carries a family of flows $\{\Upsilon^{\theta}_t\}_{\theta \in [0,2\pi)}$. These flows are given by straight-line trajectories in local coordinates in direction $\theta$, and satisfy the relations
\[
\Upsilon^{\theta}_{t+s}= \Upsilon^{\theta}_{t}\circ\Upsilon^{\theta}_{s}
\quad
\text{and}
\quad 
\Upsilon^{\theta}_{-t} = \Upsilon^{\theta+\pi}_{t}.
\]
Each translation surface comes equipped with a natural \emph{Lebesgue measure} $\Leb$, obtained by pulling back the Lebesgue measure on $\R^2$. In particular, the area of $M$ satisfies
\[
\area(M) = \Leb(M).
\]
This measure is invariant under the flow $\Upsilon^{\theta}_t$ for all $\theta$.
It was shown in \cite{KerckhoffMasurSmillie1986} that, for every translation surface $M$, the measure $\Leb$ is uniquely ergodic with respect to $\Upsilon^\theta_t$ for almost every $\theta \in [0,2\pi)$.

\subsection{Connected sums of tori}
Denote by $\cH(0)$ the collection of flat tori of area~1, which can be identified with
\[
\SL(2,\R)/\SL(2,\Z).
\]
A torus $T \in \cH(0)$ can be written as $\R^2/\Lambda$, where $\Lambda$ is a lattice in $\R^2$ of covolume $1$.
The notation $\cH(0)$ indicates that we mark a point in $\R^2/\Lambda$, for instance the class of $(0,0)$.

A pair of segments $I_1$ on $T_1$ and $I_2$ on $T_2$ have the same length and direction if there are embeddings
\[
I_1 : [a,b] \longrightarrow T_1,
\qquad
I_2 : [a,b] \longrightarrow T_2,
\]
which, in charts, are straight-line segments starting at the marked point, have length $b-a$ and have the same direction.

Opposite sides of the embedded segments
\[
I_1 \subset T_1,
\qquad
I_2 \subset T_2
\]
are identified and the connected sum
\[
T_1 \#_I T_2
\]
is the topological connected sum of $T_1$ and $T_2$ along the images of $I_1$ and $I_2$. Since these segments have the same length and direction we simply write $I$.
The resulting topological surface has genus $2$ and has two singular points $x_1,x_2$ which are the endpoints of the embedded segments.
The translation atlas away from the embedded segments is given by the translation atlases on $T_1$ and $T_2$.
For the singularities $x_1$ and $x_2$, a neighborhood $V_i$ can be taken to be of the form
\[
V_i = (D_1 \sqcup D_2)/\sim,
\]
where $D_1 \subset T_1$ and $D_2 \subset T_2$ are small disks of the same radius centered at $x_i$ and $\sim$ identifies opposite sides of the removed portion of $I_1\cup I_2$.
By taking the radius small enough, we may assume that
\[
V_1 \cap V_2 = \emptyset.
\]
The chart
\[
\psi_i : V_i \longrightarrow \R^2
\]
is a branched $2$-fold cover onto a disk in $\R^2$.
For points on $I_1\cup I_2$ that are not singular, the structure is obtained by identifying two embedded half-disks in $T_1$ and $T_2$ along their diameters, each half lying in one of the tori.
The resulting translation surface is also denoted
\[
M = T_1 \#_I T_2.
\]

Note that $T_2 \#_I T_1$ and $T_1 \#_I T_2$ are translation equivalent. Indeed, the connected sum is topologically commutative, and the natural homeomorphism exchanging the two tori can be chosen explicitly so that it is a translation in charts.

In \cite{McMullen2007}, it was proved that \emph{every} translation surface of genus $2$ with two singularities of order $1$ can be represented as a connected sum of two tori.

Order $1$ means that there is an extra $2\pi$ angle around each singularity $x_i$. In other words, since a neighborhood around each singularity is a branched $2$-fold cover of a disk, the total angle around $x_i$ is
$4\pi$.

\subsection{The strata of translation surfaces}

We denote by
$
\widehat{\cH}(1,1)
$
the collection of translation surfaces of genus $2$ with two distinguished singularities of order $1$.
Each translation surface has positive area. By $\cH^{(a)}(1,1)$ we mean translation surfaces in $\widehat{\cH}(1,1)$ of area $a$ and for area $a=1$ we write
\[
\cH(1,1) := \cH^{(1)}(1,1).
\]
The area of a translation surface coincides with the sum of the areas of the polygons in a polygonal representation.
Given $M \in \widehat{\cH}(1,1)$, we write
$
M = (S, \{x_1, x_2\}, \cA),
$
where $\cA$ is a translation atlas. We regard $\cA$ as an equivalence class under translation equivalence maps.

Let $(S', \{x'_1,x'_2\})$ be a genus $2$ surface with two distinguished points $x'_1$ and $x'_2$, called the model surface. A pair $(M,f)$ is a \emph{marking} of a translation surface $M$ if $f$ is a homeomorphism
$
f : S' \longrightarrow S
$
that preserves the labeled points:
\[
f(x'_i) = x_i, \quad i=1,2.
\]

Two markings $(M,f_1)$ and $(M,f_2)$ are said to be equivalent if there exists a translation equivalence map
\[
h : M \longrightarrow M
\]
such that
$h \circ f_1$
is isotopic to $f_2$ via an isotopy that fixes $\{x'_1,x'_2\}$ pointwise.
The collection of equivalence classes of marked translation surfaces defines the stratum $\widehat{\cH}_m(1,1)$ and the collection of equivalence classes of markings of translation surfaces of area $a$ is denoted by $\cH^{(a)}_m(1,1)$. When $a=1$, we write $\cH_m(1,1)$.
Without loss of generality, we assume that $S'=S$ and $x'_i = x_i$ for $i=1,2$. Since marked translation surfaces are classes $[(M,f)]$, to avoid using this notation we simply write $(M,f)$ for the class and for the representative.

\subsection{Manifold structure of marked strata}

A translation surface $M \in \widehat{\cH}(1,1)$ is equipped with two real $1$-forms $\rmd x$ and $\rmd y$ by pulling back the standard forms on $\R^2$ with the translation atlas. Since the transition maps are translations and representatives of the atlas $\cA$ differ by translation equivalence maps, these $1$-forms are well-defined.
These forms define cocycles
\[
\formx{M}, \ \formy{M} \in H^1(M,\Sigma;\R),
\]
obtained by integrating along oriented curves $\gamma$ representing homology classes $[\gamma] \in H_1(M,\Sigma;\Z)$:
\[
\formx{M}([\gamma]) = \int_\gamma \rmd x,
\qquad
\formy{M}([\gamma]) = \int_\gamma \rmd y.
\]

We denote by
$\justhol_M := (\formx{M}, \formy{M})$, the cocycle $\justhol_M \in H^1(M,\Sigma;\R^2)$ using the identification
\[
H^1(M,\Sigma;\R^2) \simeq H^1(M,\Sigma;\R) \oplus H^1(M,\Sigma;\R).
\]
Let
\[
\devmap : \widehat{\cH}_m(1,1) \longrightarrow H^1(S,\Sigma;\R^2)
\]
be the map that assigns to an equivalence class of a marked surface $(M,f)$ the cocycle
\[
f^*\justhol_M : [\gamma] \longmapsto \justhol_M([f(\gamma)]),
\qquad [\gamma] \in H_1(S,\Sigma;\Z).
\]
We denote by \[
\justhol_{(M,f)} := f^*\justhol_M \in H^1(S,\Sigma;\R^2) 
\]
and
\[
\formx{(M,f)} := f^*\formx{M},\quad 
\formy{(M,f)} := f^*\formy{M},
\] the corresponding cocycles in $H^1(S,\Sigma;\R)$.

Given a geodesic triangulation $\tau$ of $M$ (see \cite[\S~2.2]{ChaikaSmillieWeiss2026}), the marking $f:S\to M$ induces a triangulation
$\tau_f$
of $S$. For a cocycle
\[
\beta\in H^1(S,\Sigma;\R^2),
\]
and an oriented edge $e$ of $\tau_f$, the value $\beta(e)$ is a vector in $\R^2$. Each $2$-cell $\Delta$ of $\tau_f$ then determines a (possibly degenerate) Euclidean triangle $\beta(\Delta)\subset\R^2$ whose oriented edges are given by the vectors $\beta(e)$.

We say $\beta$ preserves the orientation of $\Delta=[e_1,e_2,e_3]$ if the determinants
\[
\det(\beta(e_1 - e_3),\beta(e_2 - e_3)) \quad \text{and} \quad \det(\justhol_M(e_1-e_3),\justhol_M(e_2-e_3))
\]
have the same sign.
We assume that every $2$-cell $\Delta \in \tau$ is non-degenerate, that is, the triangle $\justhol_M(\Delta)$ is non-degenerate. Thus, if $\beta$ preserves the orientation of $\Delta$, then $\beta(\Delta)$ is also a non-degenerate Euclidean triangle.

Define
\[
U_{f,M,\tau} \subset H^1(S,\Sigma;\R^2)
\]
to be the set of cocycles $\beta$ that preserve the orientation for every $2$-cell $\Delta \in \tau$.
This set $U_{f,M,\tau}$ is open.
Given $\beta \in U_{f,M,\tau}$, we can construct a translation surface $M_{\beta,\tau}$ as follows.
For each $2$-cell $\Delta$, let $\beta(\Delta) \subset \R^2$ be the Euclidean triangle determined by $\beta$. 
The edges of the triangles $\{\beta(\Delta)\}_{\Delta \in \tau}$ are glued according to the combinatorics of the polygonal representation of $M$ given by the triangles $\{\justhol_M(\Delta)\}_{\Delta \in \tau}$.
Denote the resulting translation surface by $M_{\beta,\tau}$.

There is a natural piecewise linear map in charts
\begin{equation}\label{eq:pw_affine_local_comparison}
g_{\beta,\tau} : M \longrightarrow M_{\beta,\tau}
\end{equation}
defined by linear maps sending the Euclidean triangles $\justhol_M(\Delta)$ to $\beta(\Delta)$. These maps are determined by the action on the vectors
\[
\justhol_M(e_1-e_3) \mapsto \beta(e_1-e_3),
\qquad
\justhol_M(e_2-e_3) \mapsto \beta(e_2-e_3)
\]
for all $\Delta = [e_1,e_2,e_3] \in \tau$.
The map $g_{\beta,\tau}$ is a homeomorphism, since it preserves the combinatorics of the polygonal representations of $M$ and $M_{\beta,\tau}$. Consequently, we obtain the homeomorphism
\[
f_{\beta,\tau} := g_{\beta,\tau} \circ f : S \longrightarrow M_{\beta,\tau},
\]
and hence the marked translation surface $(M_{\beta,\tau},f_{\beta,\tau}) \in \widehat{\cH}_m(1,1)$.

Following \cite[\S~2.2]{ChaikaSmillieWeiss2026}, the construction above gives a set
\[
V_{f,M,\tau} \subset \widehat{\cH}_m(1,1)
\]
and a map
\[
\Phi_{f,M,\tau}:U_{f,M,\tau}\longrightarrow V_{f,M,\tau},
\qquad
\beta\longmapsto (M_{\beta,\tau},f_{\beta,\tau}),
\]
satisfying
\[
\devmap\circ \Phi_{f,M,\tau}=\mathrm{Id}_{U_{f,M,\tau}}.
\]
In particular, $\devmap$ is injective on $V_{f,M,\tau}$.

We fix a marked translation surface $(M,f)$ and a triangulation $\tau$ to define $V_{f,M,\tau}$, $U_{f,M,\tau}$ and $\Phi_{f,M,\tau}$. One checks that these do not depend on the choice of $\tau$, so we write $V_{f,M}$, $U_{f,M}$ and $\Phi_{f,M}$.
The collection $\{V_{f,M}\}$ defines a topology on $\widehat{\cH}_m(1,1)$ and the collection of charts $\{(V_{f,M},\devmap)\}$ defines an atlas on $\widehat{\cH}_m(1,1)$. We call this atlas the \emph{period coordinates}. The topology we defined is the coarsest topology for which each chart map is continuous.
The transition maps between charts are linear maps between open subsets of
$
H^1(S,\Sigma;\R^2)
$.
Therefore, $\widehat{\cH}_m(1,1)$ has the structure of a linear manifold.

The tangent space at $(M,f)$ is identified with
$T_{(M,f)}\widehat{\cH}_m(1,1) \simeq H^1(S,\Sigma;\R^2)$.
The tangent bundle $T\widehat{\cH}_m(1,1)$ is identified with
$\widehat{\cH}_m(1,1) \times H^1(S,\Sigma;\R^2)$.

\subsection{Manifold and orbifold structure}

Let $\Mod(S,\{x_1,x_2\})$ be the mapping class group, that is, the group of isotopy classes of orientation preserving homeomorphisms of $S$ fixing the set $\{x_1,x_2\}$ pointwise. 
This group acts on $\widehat{\cH}_m(1,1)$ by precomposition of the marking:
\[
[h]\cdot (M,f) := (M, f \circ h^{-1}), \qquad [h] \in \Mod(S,\Sigma).
\]
This action is continuous, \emph{almost free} and \emph{proper}. Almost free means that for every $(M,f) \in \widehat{\cH}_m(1,1)$, the stabilizer 
\[
\Stab(M,f) :=\{[h] \in \Mod(S,\Sigma):(M,f\circ h) = (M,f)\}
\]
is finite.
Proper (or properly discontinuous) means that  
for every compact set $K \subset \widehat{\cH}_m(1,1)$, the set
\[
\{[h] \in \Mod(S,\Sigma) : [h]K \cap K \neq \emptyset\}
\]
is finite.

The group $\Mod(S,\Sigma)$ acts transitively on the fibers
\[
\{(M,f) \mid f : S \to M \text{ is a marking}\}.
\]
Therefore, the projection
\[
\widehat{\cH}_m(1,1) \longrightarrow \widehat{\cH}(1,1), \quad (M,f) \longmapsto M
\]
equips $\widehat{\cH}(1,1)$ with the quotient topology
\[
\widehat{\cH}(1,1) = \widehat{\cH}_m(1,1)/\Mod(S,\Sigma).
\]
Moreover, the linear manifold structure of $\widehat{\cH}_m(1,1)$ equips $\widehat{\cH}(1,1)$ with an orbifold structure.
We consider the $\Mod(S,\Sigma)$-action on $H^1(S,\Sigma;\R^2)$ by precomposition, that is, if $[h] \in \Mod(S,\Sigma)$ and $\beta \in H^1(S,\Sigma;\R^2)$, then
\[
[h]\beta: \gamma \mapsto \beta(h^{-1}(\gamma)).
\]

\subsubsection{Stabilizers}
Suppose that $[h] \in \Stab(M,f) \neq \{Id\}$ and $[h] \neq Id$. 
Then $(M,f)$ and $(M,f \circ h^{-1})$ represent the same marked surface. This means there exists a translation equivalence
\[
g : M \longrightarrow M
\]
such that $f \circ h^{-1}$ and $g \circ f$ are isotopic.

\begin{ex}
    
Let $M = T_1 \#_I T_2$ be the translation surface obtained by the connected sum of two tori. Suppose initially that $T_1$ and $T_2$ are the same torus. Thus $M=T \#_I T$ and $I\subset T$ is a geodesic segment. Denote by $\partial I \subset T$ the two endpoints of $I$.
A marking can be described by labeling each copy of the torus $T$. Then $T_{\text{A}} \#_I T_{\text{B}}$ and $T_{\text{B}} \#_I T_{\text{A}}$ define two markings of $M$, the map $\iota_M$ that flips the labels 
\[
\iota_M: (x,\text{A}) \longleftrightarrow (x,\text{B}) \quad x \in T\setminus\{\partial I\}
\]
is a translation in charts and fixes the singularities of $M$ pointwise. Hence, the markings $T_{\text{A}} \#_I T_{\text{B}}$ and $T_{\text{B}} \#_I T_{\text{A}}$ belong to the same equivalence class in $\widehat{\cH}_m(1,1)$.
\end{ex}

Once and for all, for every surface that arises as two tori glued along a slit, we denote by
\[
\iota_M:M \longrightarrow M
\]
the involution that exchanges the labels of the copies of the torus $T$  in $M$.
The involution $\iota_M$ is nontrivial on absolute homology $H_1(M;\Z)$, hence is not isotopic to the identity.

Let $f : S \to M$ be a marking and $\iota:M\to M$ be a translation equivalence map that is not isotopic to the identity. Then $\iota \circ f:S\to M$ is also a marking. By definition, it is immediate that as classes 
\[
(M,\iota\circ f) = (M,f).
\]
Indeed, the class $[h]=[f^{-1}\circ \iota \circ f] \in \Mod(S,\Sigma)$ acts in a nontrivial way on $H_1(S,\Sigma;\Z)$ hence it is not the identity and 
\[
[h](M,f) = (M,f\circ f^{-1}\circ \iota \circ f) = (M,\iota \circ f) = (M,f).
\]
Therefore, the stabilizer $\Stab(M,f)$ is nontrivial.

Let $\iota$ be a nontrivial translation equivalence $\iota : M \to M$  for $M \in \widehat{\cH}(1,1)$.
For a fixed direction $\theta$, there are exactly two prongs at each singularity. Therefore, any such $\iota$ must permute the prongs \emph{fixing the singularities pointwise}, this implies that $\iota^2 = \Id_{M}$ is the identity map. The quotient map $M \to M/\iota$ is a 2-fold branched covering and since $\iota$ is non-trivial, $M/\iota$ must be homeomorphic to a torus with two ramification points. The quotient map endows $M/\iota$ with a translation atlas,  hence $M = M/\iota \#_I M/\iota$ for some geodesic segment $I \subset M/\iota$ connecting the ramification points. This shows that for every $M\in\widehat{H}(1,1)$, the surfaces that are 2-fold branched covers of tori are the only translation surfaces of genus 2 with two singularities that have a non-trivial translation equivalence and in fact one, $\iota_M$.

We denote by
\[
\widehat{\cE}_m \subset \widehat{\cH}_m(1,1)
\]
the set of marked translation surfaces with nontrivial stabilizer.
Let $\widehat{\cE}\subset \widehat{\cH}(1,1)$ be its image under the quotient map. 
When we restrict to area $a$, we denote the corresponding loci by $\cE_m^{(a)} \subset \widehat{\cE}_m$ and $\cE^{(a)} \subset \widehat{\cE}$. Likewise, when $a=1$, we write $\cE_m$ and $\cE$.

\subsubsection{Orbifold charts.}
An orbifold atlas for $\widehat{\cH}(1,1)$ is given by charts of the form
\[
(U_{M,f}, \Phi_{M,f}, \Stab(M,f))
\]
where $\Stab(M,f)$ acts on $H^1(S,\Sigma;\R^2)$ by precomposition on cocycles.
If $(M,f) \notin \widehat{\cE}_m$, then $\Stab(M,f) = \{\mathrm{Id}\}$.
Otherwise,
\[
\Stab(M,f) = \{\Id, [f^{-1} \circ \iota_M \circ f ]\},
\]
where $\iota_M$ corresponds to the involution of $M$ described above.

Let $(M,f) \in \widehat{\cH}_m(1,1)$ with $\Stab(M,f) \neq \{\Id\}$. The marked translation surfaces 
\[
(M_{\beta,\tau},f_{\beta,\tau})\in V_{M,f} 
\quad
\text{and} 
\quad
(M_{\beta,\tau},f_{\beta,\tau}\circ f^{-1} \circ \iota_M \circ f)
\]
are the same. This is because 
\begin{enumerate}
    \item $f_{\beta,\tau} = g_{\beta,\tau} \circ f$ where $g_{\beta,\tau}$ is the map in \cref{eq:pw_affine_local_comparison},
    \item the composition of $g_{\beta,\tau}\circ \iota_M \circ g_{\beta,\tau}^{-1}$ and $f_{\beta,\tau}\circ f^{-1} \circ \iota_M \circ f$ is exactly $f_{\beta,\tau}$ and
    \item $g_{\beta,\tau}\circ \iota_M \circ g_{\beta,\tau}^{-1}: M_{\beta,\tau} \to M_{\beta,\tau}$ is a translation equivalence.
\end{enumerate}
Then $\Stab(M,f)U_{M,f} = U_{M,f}$.

If $\beta \in \widehat{\cH}_m(1,1)$ represents a vector in the tangent space $T_{(M,f)}H^1(S,\Sigma;\R^2)$ at $(M,f) \in \widehat{\cE}_m$, the action of the nontrivial element $[h]$ of the stabilizer identifies $\beta$ and $\beta \circ h$ in the tangent space of $M \in \widehat{\cH}(1,1)$. In other words, any deformation $M'$ of $M$ can be studied by choosing
either markings $f:S \to M$ and $f':S \to M'$, or the markings $f:S \to M$ and $f'\circ h :S \to M'$ in order to make a comparison in period coordinates. This will be a recurrent idea in the proofs.

\subsubsection{Dimension}
The manifold $\widehat{\cH}_m(1,1)$ has real dimension
\[
\dim_{\R} \widehat{\cH}_m(1,1) =\dim_{\R} H^1(S,\{x_1,x_2\};\R^2)= 10
\]
and the quotient $\widehat{\cH}(1,1)$ has dimension $10$ as an orbifold.
The area map is a continuous function $\widehat{\cH}(1,1) \to \R_{>0}$ and invariant under the action of $\Mod(S,\Sigma)$. Hence the fixed-area strata $\cH_m^{(a)}(1,1)$ and $\cH^{(a)}(1,1)$ have codimension 1. Thus
\[
\dim_{\R} \cH_m^{(a)}(1,1) = 9,
\qquad
\dim_{\R} \cH^{(a)}(1,1) = 9.
\]
The locus $\widehat{\cE}_m \subset \widehat{\cH}_m(1,1)$ is a submanifold defined by linear constraints on period coordinates. The restrictions are 
\begin{equation} \label{eq:restiction_orbifold_sublocus}
\devmap(M,f)([\gamma_j^1]) = \devmap(M,f)([\gamma_j^2]),\quad j=1,2
\end{equation}
where $\{\gamma^k_j\}_{j,k=1,2}$ are closed curves in $S$ generating a symplectic basis for $H_1(S;\Z)$ viewed as elements of $H_1(S,\Sigma;\Z)$.
Thus $\widehat{\cE}_m$ has codimension $4$ because the restrictions in \cref{eq:restiction_orbifold_sublocus} gives two equations with values in $\R^2$ and hence
\[
\dim_{\R} \widehat{\cE}_m = \dim_{\R} \widehat{\cE}= 6,
\qquad
\dim_{\R} \cE^{(a)}_m = \dim_{\R} \cE^{(a)}= 5.
\]

\subsubsection{Comparison maps}
Let $M$, $M_{\beta,\tau}$ be translation surfaces and $g_{\beta,\tau}$ be as in the discussion of \cref{eq:pw_affine_local_comparison}. The map
\[
g_{\beta,\tau} : M \longrightarrow M_{\beta,\tau}
\]
is piecewise linear in charts and differentiable on the interior of each $2$-cell.

To say that $M_j \to M$ as $j \to \infty$ is equivalent to choosing markings $(M_j,f_j)$ and $(M,f)$ such that, for sufficiently large $j$, $(M_j,f_j) \in V_{f,M}$ and the comparison maps
\[
\phi_j := f \circ f_j^{-1} : M_j \longrightarrow M
\]
are piecewise affine in charts and their derivatives wherever defined converge to the identity matrix.

\subsection{Linear action}

Let $\SL(2,\R)$ be the group of $2 \times 2$-matrices with determinant~$1$.
We distinguish two particular subgroups:
\[
A =
\left\{
g_t :=
\begin{pmatrix}
e^t & 0 \\
0 & e^{-t}
\end{pmatrix}
: t \in \R
\right\}
\quad
\text{and}
\quad
U =
\left\{
u_s :=
\begin{pmatrix}
1 & s \\
0 & 1
\end{pmatrix}
: s \in \R
\right\}.
\]
Denote by $P$ the group $\{g_tu_s:t,s \in \R\}$ obtained by matrix multiplication of elements in $A$ and $U$.
Let $a \in \SL(2,\R)$ and let $M$ be a translation surface.
The matrix $a$ acts on
$M=(S,\Sigma,\cA)$
by composition in the charts: if
$(U_\alpha,\varphi_\alpha) \in \cA$, define
$(U_\alpha,a\varphi_\alpha)$.
Write
$a\cA :=
\left\{
(U_\alpha,a\varphi_\alpha) :
(U_\alpha,\varphi_\alpha)\in \cA
\right\}$.
Then
\[
aM := (S,\Sigma,a\cA).
\]
$\SL(2,\R)$ acts on $H^1(S,\Sigma;\R^2)$ as a linear map on the coefficients $\R^2$.
In a polygonal representation $\{P_\Delta\}/\sim$ of $M$, we can view $aM$ as the surface obtained from the polygons $\{aP_\Delta\}$, where $a$ acts linearly on the polygons and the gluing is done using the same combinatorics as for $M$.
As a consequence, for every $a \in \SL(2,\R)$ and $M \in \widehat{\cH}(1,1)$, we obtain an \emph{affine comparison homeomorphism}
\[
\phi_a : M \longrightarrow aM,
\]
since it is a linear map in charts and the derivative is $a$.
This map satisfies the equivariant property
\[
\justhol_{aM}(\phi_a(\gamma))
=
a\justhol_M(\gamma) \quad \text{for every curve }~ \gamma \subset M.
\]
The action on $\widehat{\cH}(1,1)$ is continuous and it lifts to a continuous action on $\widehat{\cH}_m(1,1)$ by
\[
(M,f) \longmapsto (aM,\phi_a\circ f).
\]
The $\SL(2,\R)$-action has many properties: It is equivariant with respect to the quotient map
$\widehat{\cH}_m(1,1) \to \widehat{\cH}(1,1)$,
preserves area so $\cH^{(r)}_m(1,1)$ and $\cH^{(r)}(1,1)$ are invariant,
it is equivariant on the developing map 
\[
\dev{aM}{\phi_a\circ f)} = af^*\justhol_{M}
\]
and it leaves invariant the loci
$\widehat{\cE}_m$
and
$\widehat{\cE}$.

\section{Rel foliation and real Rel flow}\label{sec:rel_definitions}

Let 
\[
\Res : H^1(S,\Sigma;\R^2) \longrightarrow H^1(S;\R^2)
\]
be the restriction map induced by the inclusion $H_1(S;\Z) \hookrightarrow H_1(S,\Sigma;\Z)$.
Since $|\Sigma|=2$, the kernel
\[
\frR := \Ker(\Res)
\]
is non-trivial and is a subspace of $H^1(S,\Sigma;\R^2)$ of dimension $2$. The cocycles in $\frR$ can be identified with equivalence classes of $\R^2$-valued functions on $\Sigma$, where $\beta_1,\beta_2:\Sigma \to \R^2$ are equivalent if $\beta_1-\beta_2$ is constant. See the definitions in \cite{BainbridgeSmillieWeiss2022}.
We identify
\[
\frR \simeq \frR_x \oplus \frR_y
\]
using the identification
\[
H^1(S,\Sigma;\R^2) \simeq H^1(S,\Sigma;\R) \oplus H^1(S,\Sigma;\R).
\]
The foliation obtained by integrating $\frR$ on $\widehat{\cH}_m(1,1)$ is called the full \emph{Rel foliation}.
The subspace
\[
\frR_x \simeq \frR_x \oplus 0 \subset \frR
\]
defines a subfoliation on $\widehat{\cH}_m(1,1)$ whose leaves are $1$-dimensional.
Given $(M,f) \in \widehat{\cH}_m(1,1)$, we denote by
\[
\{\Rel_t(M,f): t \in D_{(M,f)}\}
\]
the path satisfying the ODE
\[
\Rel_0(M,f) = (M,f),
\qquad
\frac{d}{dt}\Rel_t(M,f) = 1 \in \frR_x,
\]
with maximal domain $D_{(M,f)} \subset \R$.
The cocycle $1 \in \frR_x$ can be interpreted as measuring the signed horizontal displacement from $x_1$ to $x_2$ on $S$ according to the translation structure of $(M,f)$.
The map $\Res$ is equivariant with respect to the action of $\Mod(S,\Sigma)$, so the paths $\{\Rel_t(M,f)\}$ descend to well-defined paths on $\widehat{\cH}(1,1)$.

Let
\[
\widehat{\cR}_{\infty,m} \subset \widehat{\cH}_m
\quad \text{and} \quad
\widehat{\cR}_{\ge 0,m} \subset \widehat{\cH}_m
\]
be the subsets of surfaces for which $D_{(M,f)} = \R$ and $D_{(M,f)} = [0,\infty)$, respectively. Both $\widehat{\cR}_{\infty,m}$ and $\widehat{\cR}_{\ge 0,m}$ are open by standard ODE arguments. Thus they map to open sets $\widehat{\cR}_{\infty}$ and $\widehat{\cR}_{\ge0}$ respectively. These sets are open and dense in $\widehat{\cH}(1,1)$. We remark that $\widehat{\cR}_{\infty} \subsetneq \widehat{\cR}_{\ge 0} \subsetneq \widehat{\cH}$. The issue of defining $\Rel_tM$ for all $t$ was studied by \cite{MinskyWeiss2015}, they proved that for $M\in \widehat{\cH}(1,1)$, $\Rel_tM$ is defined if and only if there are no horizontal saddle connections $\gamma$ in $M$ from $x_1$ to $x_2$ such that $\holx{M}{\gamma} = -t$. 
It was proved in \cite{BainbridgeSmillieWeiss2022} that $\widehat{\cR}_\infty$ is dense, which implies that $\widehat{\cR}_{\ge 0}$ is also dense. Moreover, surfaces lying in the same Rel leaf have the same area.

We write $\Rel_t M$ for the image of $\Rel_t(M,f)$ under the quotient map. In \cite[Proposition~4.10]{BainbridgeSmillieWeiss2022}, the flow property is established: if $\Rel_{t_1}M$ and $\Rel_{t_2}(\Rel_{t_1} M)$ are defined, then $\Rel_{t_1+t_2}M$ is defined and
\[
\Rel_{t_1+t_2}M = \Rel_{t_2}(\Rel_{t_1} M).
\]
Moreover, for each $t \in D_{(M,f)}$, the map
\[
(M,f) \longmapsto \Rel_t(M,f)
\]
is continuous at $(M,f)$. Consequently, the induced map
\[
M \longmapsto \Rel_t M
\]
is continuous at $M$ whenever $\Rel_t M$ is defined. With the identification $\frR_x \simeq \R$, we may view motion along the real Rel leaves as a flow called the \emph{real Rel} flow.

For every translation surface $M$, there exists $\varepsilon_M>0$ such that $\Rel_t M$ is defined for all $|t| < \varepsilon_M$. For such $t$, lifting to the marked stratum, we define the \emph{real Rel comparison map}
\[
\phi_t: M \longrightarrow \Rel_t M
\]
using the comparison map of \cref{eq:pw_affine_local_comparison} with $\beta = t\cdot 1 \in \frR_x \oplus 0$.

In local coordinates,
\[
\holx{\Rel_t M}{\phi_t(\gamma)} = \holx{M}{\gamma} + t,
\qquad
\holy{\Rel_t M}{\phi_t(\gamma)} = \holy{M}{\gamma}
\]
for every saddle connection $\gamma \subset M$ from $x_1$ to $x_2$, and
\[
\holx{\Rel_t M}{\phi_t(\gamma)} = \holx{M}{\gamma},
\qquad
\holy{\Rel_t M}{\phi_t(\gamma)} = \holy{M}{\gamma}
\]
for every closed curve $\gamma \subset M$.
This map can be extended for all $t$ for which $\Rel_t M$ is defined by composing the local comparison maps from \cref{eq:pw_affine_local_comparison}. Although the resulting map is not canonical, its homotopy class (after composition with a marking of $M$) is well-defined. See for instance the map in the proof of \cite[Proposition~6.1]{BainbridgeSmillieWeiss2022}.
A useful feature of real Rel leaves is that all surfaces in the same leaf share the same horizontal foliation type.

Let
\[
p = \begin{pmatrix}
    a & b \\ 0 & a^{-1}
\end{pmatrix} \in \SL(2,\R)\qquad a>0
\]
be an upper triangular matrix. Then the actions of the upper triangular group and the real Rel flow are equivariant. That is, whenever $\Rel_tM$ is defined, $\Rel_{at}(pM)$ is also defined and
\[
p \Rel_t M = \Rel_{at}(pM).
\]

The semidirect product $P \ltimes \R$ acts on $\widehat{\cR}_{\infty}$ via
\[
M \longmapsto (p,t)\cdot M := \Rel_{at}(pM),
\]
and this defines a group action. 
Similarly, the semidirect product $P \ltimes [0,\infty)$ acts on $\widehat{\cR}_{\ge 0}$ via the same formula
\[
M \longmapsto (p,t)\cdot M := \Rel_{at}(pM),
\]
defining a semigroup action.

\subsection{The real Rel flow on double covers of tori}
The locus $\cE$ is invariant under the real Rel flow, as can be seen from its effect on period coordinates and the preservation of area.

Fix a torus $T \in \cH^{(1/2)}(0)$ and denote by $\cE(T) \subset \cE$ the collection of surfaces $M$ such that the quotient $M/\iota_M$ is translation equivalent to $T$.

Strictly speaking, the quotient $M/\iota_M$ has two marked points corresponding to the branch points. However, by forgetting one of these marked points, we may regard $M/\iota_M$ as an element of $\cH^{(1/2)}(0)$. From now on, we will omit the specification that $T \in \cH^{(1/2)}(0)$ and simply write $T \in \cH(0)$, since we may rescale so that $M = T \#_I T$ has area~$1$.

\begin{thm} \label{thm:real_rel_classifi}
    Let $T \in \cH(0)$ be a torus.
    Then every forward (backward) complete real Rel trajectory in $\cE(T)$ is either:
    \begin{enumerate}
        \item Periodic,
        \item \label{item:equidist} Dense and equidistributed with respect to the natural probability measure on $\cE(T)$.
    \end{enumerate}
\end{thm}

\begin{rmk}
In the situation of \cref{item:equidist}, the real Rel flow is uniquely ergodic. \Cref{thm:real_rel_classifi} follows from the fact that $\cE(T)$ can be viewed as a translation surface whose Veech group is a lattice and that the real Rel flow corresponds to the horizontal straight-line flow on it, together with \cite[Theorem~1]{Schmoll2005}; see also \Cref{thm:rel_modular_fibers}.
\end{rmk}

\begin{prop}\label{prop:non_minimal_surfaces}
    Let $T\in \cH(0)$ be a torus with no horizontal closed geodesics. The horizontal flow on $M \in \cE(T)$  is not minimal if and only if $M=T \#_I T$ where $I\subset T$ is a horizontal segment.
\end{prop}

Let $\alpha \in [0,1) \setminus \bbQ$ be irrational, and let $I \subset [0,1)$ be a subset of the form
\[
I = [0,a)\cup[b,1)
\quad\text{or}\quad
I = [a,b),
\]
where $0 \le a < b \le 1$ and $0 < |I| < 1$.

Let $X = [0,1) \times \{-1,1\}$, where addition on $[0,1)$ is taken modulo $1$ and $\{-1,1\}$ is endowed with multiplication. Define
\[
\cS_{I,\alpha} : X \to X, \qquad
\cS(x,\eps) = (x+\alpha,\, f(x)\eps),
\]
where
\[
f(x) = \begin{cases}
-1 & x \in I,\\
1 & x \notin I.
\end{cases}
\]
Accordingly, the map $\cS_{[0,1)\setminus I,\alpha}$ is given by
\[
(x,\eps) \longmapsto (x+\alpha,\,-f(x)\eps),
\]
where $[0,1)\setminus I$ denotes the complement of $I$.

In \cite{Veech1969}, W.~Veech gave conditions on $\alpha$ and the length $|I|$ under which one of the skew products $\cS_{I,\alpha}$ or $\cS_{[0,1)\setminus I,\alpha}$ is minimal but not uniquely ergodic. This paper is historically significant as it provides one of the first examples of such behavior for interval exchange transformations, although neither the terminology of IETs nor that of translation surfaces appears. The original motivation was to address a different problem, see \cite[Theorem~1]{Veech1969}.

We restate the results of \cite{Veech1969} relevant to this paper and indicate where the main ideas of the proof can be found in the original article.

Denote by $\Leb$ the Lebesgue measure on $[0,1)$, let $\#$ be the counting measure on the set $\{-1,1\}$. The product $\Leb \otimes \#$ is the natural measure on $[0,1) \times \{-1,1\}$,
with 
\[\Leb \otimes \# \left( [0,1) \times \{-1,1\} \right) = 2.\]
Let $\hat{\iota}$ be the map
\[
\hat{\iota}:[0,1) \times \{-1,1\} \longrightarrow 
[0,1) \times \{-1,1\}, \quad 
(x,\eps) \longmapsto (x,-\eps).
\]

\begin{thm}\label{thm:nue_skew_prod}
Let $\alpha \in (0,1) \setminus \bbQ$ and let $I \subset [0,1)$ be as above.
\begin{enumerate}
\item \label{item:1skew_prod}
If $\alpha$ has unbounded partial quotients, then there exists an uncountable
set $K_1$ of measure zero such that if $|I| \in K_1$, only one of the skew products
$\cS_{I,\alpha}$ or $\cS_{[0,1) \setminus I,\alpha}$ is minimal and uniquely ergodic. The other is minimal and admits only two invariant ergodic probability measures $\mu_1$ and $\mu_2$ that are absolutely continuous with respect to
$\Leb \otimes \#$. The measures $\mu_1$ and $\mu_2$ are exchanged by $\hat{\iota}$, that is
\[
\hat{\iota}^*\mu_1=\mu_2, \qquad \hat{\iota}^*\mu_2 = \mu_1,
\]
and
\[
\Leb \otimes \# = \mu_1 + \mu_2.
\]

\item \label{item:2skew_prod}
If $\alpha$ has bounded partial quotients and
$|I| \notin \{m\alpha + n : m,n \in \Z\}$, then $\cS_{I,\alpha}$ and $\cS_{[0,1)\setminus I, \alpha}$ are minimal and uniquely ergodic.

\item \label{item:3skew_prod}
If $|I| \in \{m\alpha + n : m,n \in \Z\}$, then exactly one of $\cS_{I,\alpha}$ or $\cS_{[0,1)\setminus I,\alpha}$ is minimal and uniquely ergodic. The other is not minimal and decomposes into two minimal components exchanged by $\hat{\iota}$, each supporting an invariant ergodic probability measure given by the restriction of $\Leb \otimes \#$.
\end{enumerate}
\end{thm}

\begin{proof}[References for the proof]
The argument is to reduce the problem to solving a cohomological equation, see \cite[Proposition 2]{Veech1969}. This is inspired by a classical technique introduced in Furstenberg's work \cite{Furstenberg1961}.
That is, find a function $g:[0,1) \to \bbC$
which solves one of the equations
\begin{equation}
\label{eq:veech_1}
g(x + \alpha) = f(x)g(x),\quad \Leb\text{-a.e.}\;x
\end{equation}
or
\begin{equation}
\label{eq:veech_2}
g(x + \alpha) = -f(x)g(x),\quad \Leb\text{-a.e.}\;x.
\end{equation}
It is proven in \cite[Corollary 2]{Veech1969}, that at least one of the skew products $\cS_{I,\alpha}$ or $\cS_{[0,1) \setminus I, \alpha }$ is minimal and uniquely ergodic, because \cref{eq:veech_1,eq:veech_2} cannot be solved simultaneously in a nontrivial way. 

If there is a nontrivial solution for \cref{eq:veech_1} (respectively \cref{eq:veech_2}), we can assume 
\[g:[0,1) \to \{-1,1\}.\]
If $g$ is continuous, then $\cS_{I,\alpha}$ (respectively $\cS_{[0,1)\setminus I,\alpha}$) is not minimal. If $g$ is discontinuous but measurable, then $\cS_{I,\alpha}$ (respectively $\cS_{[0,1)\setminus I,\alpha}$) is minimal but not uniquely ergodic. The sets
\[
A_{-1}=\{(x,-g(x)): x \in [0,1)\}
\quad
\text{and}
\quad
A_{1}=\{(x,g(x)): x \in [0,1)\}
\]
are  $\cS_{I,\alpha}$-invariant (respectively $\cS_{[0,1)\setminus I,\alpha}$-invariant), disjoint, have the same non-zero measure and are either open if $g$ is continuous or measurable if $g$ is measurable but not continuous. 

The proof of \cref{item:1skew_prod} follows from
\cite[Theorem~3]{Veech1969}. The set $K_1$ depends on $\alpha$ since it is defined using Ostroswski expansions. It turns out that $K_1$ is uncountable if and only if $\alpha$ has unbounded partial quotients. That $K_1$ has measure zero follows
from \cite[Theorem~2]{Veech1969} and the discussion following it. The
existence of two invariant ergodic probability measures that are exchanged by
$\hat{\iota}$ and whose sum is $\Leb \otimes \#$ follows from the
comments preceding \cite[Proposition~2]{Veech1969}.

The proof of \cref{item:2skew_prod} follows from \cite[Proposition~7]{Veech1969}. Observe that 
\[|I| = 1 - \left|[0,1) \setminus I \right|
\]
then 
\[|I|,~\left|[0,1) \setminus I \right| \in \{m\alpha + n : m,n \in \Z\}.\]

The limit
\[
h_n^2=\left(\int_{[0,1)}f(x+(n-1)\alpha) \cdots f(x) \rmd\Leb(x)\right)^2 \longrightarrow 1 \quad \text{as } \quad
\norm{n\alpha} \to 0
\]
is equivalent to solving \cref{eq:veech_1} or \cref{eq:veech_2} by \cite[Propositions~4,~5~and~6]{Veech1969}. In \cite[Proposition 7]{Veech1969}, it is proved that when $\alpha$ has bounded partial quotients, the limit cannot hold.

\Cref{item:3skew_prod} follows from the first three paragraphs of
\cite[\S 4]{Veech1969}, the argument proves that $h^2_n \to 1$ as $\norm{n \alpha} \to 0$. Again, \cite[Propositions~4,~5~and~6]{Veech1969} imply that either $\cS_{I,\alpha}$ or $\cS_{[0,1)\setminus I,\alpha}$ is not ergodic with respect to $\Leb \otimes \#$. The skew product that is not ergodic cannot be minimal, which can be seen using a geometric interpretation that we introduce next and \Cref{prop:proof_part_3}. To the best of our knowledge, Veech did not prove this in his paper. See the comment at the end of the proof of \cite[Proposition 6]{Veech1969}.
\end{proof}

\subsection{Geometric interpretation of Veech's skew product} \label{sec:geom_interpretation}
A geometric interpretation of the skew product $\cS$ in the context of translation surfaces appears in \cite{MasurTabachnikov2002} and \cite{MasurSmillie1991}.
We give a similar interpretation to connect \Cref{thm:nue_skew_prod}
with the results of this paper.

Consider the torus $T = \R^2 / \Lambda \in \cH(0)$ where the lattice is
\begin{equation}\label{eq:normal_lattice}
\Lambda = \myspan\{(0,1),(1,\alpha)\}
\end{equation}
and $\alpha \in (0,1)$ is irrational. This guarantees that the torus
$T$ has no horizontal closed geodesics.

Let $I \subset T$ be a vertical segment of length $|I|$ with one endpoint
at the marked point. Let $M = T \#_I T$ be the surface obtained by
gluing along the segment $I$.
Let $\varsigma \subset M$ be a vertical closed geodesic and define
$X = \varsigma \cup \iota(\varsigma) \subset M$. Since the length of
$\varsigma$ is $1$, the length of $X$ is $2$.
The first return map of the horizontal flow on $M$ to $X$ is
isomorphic to the skew product $\cS_{I',\alpha}$ where
$I' \subset [0,1)$ with $|I'| = |I|$. This is in fact only a measurable isomorphism with the length form $\rmd y$ on $X$ and $\Leb$ on $[0,1)$. However this causes no
difficulty in the sequel since the problem of extending to a
homeomorphism occurs on a dense countable subset of $X \subset M$. \par
A slight modification of the previous construction can be obtained by allowing $I \subset T$ to be any geodesic segment that is not closed. The resulting construction and the associated isomorphism depend only on $\alpha$ and the value of $\holy{T}{I}$.

The following lemma allows us to normalize every surface $M' \in \cE(T')$ for a given $T' \in \cH(0)$. This normalization simplifies many calculations since the horizontal flow on $M'$ can then be understood via \Cref{thm:nue_skew_prod}.

\begin{lem} \label{lem:change_coordinates}
Let $T'$ be a torus with no horizontal closed geodesics. Then there exists an upper triangular matrix $p \in \SL_2(\R)$ such that $T = pT' \in \cH(0)$ has no horizontal closed geodesics and has a vertical closed geodesic of length $1$.
\end{lem}

\begin{proof}
Suppose that $T' = \R^2/\Lambda'$, where the lattice $\Lambda'$ is of the form
\[
\Lambda' = \myspan\{(a,b),(c,d)\}.
\]
Since $T'$ has no horizontal closed geodesics, we must have $d \neq 0$
and $b/d \notin \bbQ$. Without loss of generality we assume that
$\area(T') = ad - bc = 1$.

Consider the matrix
\[
p =
\begin{pmatrix}
d & -c \\
0 & \frac{1}{d}
\end{pmatrix}.
\]
The resulting lattice is
\[
\begin{split}
\Lambda
&= p\Lambda' = \myspan\{(ad-bc,b/d),~(0,1)\}\\
&= \myspan\{(1,\alpha),~(0,1)\}
\end{split}
\]
where $\alpha = b/d$.

Hence
\[
T = pT' = \R^2/\Lambda,
\]
which has a vertical closed geodesic of length $1$ and no horizontal
closed geodesics.
\end{proof}

If $M' = T' \#_{I'} T'$, the matrix $p$ normalizing $T'$ preserves horizontal directions. Hence the horizontal foliations on $M'$ and $M = pM'$ behave in the same way. 
Consequently, the transverse measures for the horizontal foliations on $M'$ and on $M$ are in one-to-one correspondence with the invariant measures of the skew product $\cS_{I,\alpha}$ associated with the normalized surface $M$.

\begin{rmk}\label{rmk:nue}
\Cref{item:1skew_prod} in \Cref{thm:nue_skew_prod} provides sufficient conditions for the skew product $\cS_{I,\alpha}$ or $\cS_{[0,1) \setminus I,\alpha}$ to be minimal and not uniquely ergodic. In \cite[Question~2]{Veech1969}, Veech asked whether these conditions are also necessary. In \cite[Section~5]{EskinCheung2007}, the authors answered this question in the affirmative. That is, if one of the skew products $\cS_{I,\alpha}$ or $\cS_{[0,1) \setminus I,\alpha}$ is minimal and not uniquely ergodic, then necessarily $\alpha$ has unbounded partial quotients and
$|I| \in K_1$.
\end{rmk}

\subsection{Presence of horizontal saddle connections}
\label{sec:horizontal_saddle_connections}

We prove {\Cref{thm:nue_skew_prod} (\cref{item:3skew_prod})} using the geometric interpretation.
We start with the following.
\begin{prop}\label{prop:proof_part_3}
Let $\alpha \in (0,1)$ be irrational.
Let $T$ be a torus where the lattice that determines $T$ is as in \cref{eq:normal_lattice}.
Let  $M \in \cE(T)$ be a surface with two horizontal saddle connections. Then, $M$ is obtained by a representation where either
\begin{itemize}
    \item  $I$ is a horizontal segment. In this case, the horizontal straight line flow has two minimal components or
    \item $\holy{M}{I} \in \{m\alpha+n : m,n \in \Z\}$ and the horizontal straight line flow is minimal and uniquely ergodic.
\end{itemize}
\end{prop}
\begin{proof}
    This follows from \cite[Theorem~7.13~items~2~and~3]{BainbridgeSmillieWeiss2022} in the case $d=2$.

Let $\alpha \in (0,1)$ be irrational and consider the normalized
construction $T \#_I T$ where the lattice that determines $T$ is as in \cref{eq:normal_lattice} and $I \subset T$ is a vertical geodesic
segment with $|I| \in \{m\alpha+n : m,n \in \Z\} \cap (0,1)$.
By the choice of the segment $I$, surface $M$ contains two  horizontal saddle connections that
connect distinct singularities. The union of these horizontal saddle connections forms a closed curve that either separates the surface into two isometric tori or does not separate $M$.
In the former case, the horizontal flow on each torus is minimal, hence they are minimal components. 
Thus the skew product
$\cS_{I',\alpha}$ with $|I'| = |I|$ is not minimal and therefore not
ergodic.
In the latter case, the surface $M$ has a polygonal representation as
a single torus $T''$ with no horizontal closed geodesics and with two
horizontal segments identified along their opposite sides. The
horizontal flow on $M$ is therefore minimal and uniquely ergodic
since the horizontal flow on $T''$ is uniquely ergodic. Thus the skew product $\cS_{I',\alpha}$ is minimal and uniquely ergodic.
\end{proof}

\section{Tremors} \label{sec:tremors}
In this section we recall the basics on transverse measure, foliation cocycles and the tremor map.

\subsection{Transverse measures and foliation cocycles}

We recall the basics on transverse measures and foliation cocycles. We refer the reader to \cite{FarbMargalit}, \cite{ChaikaSmillieWeiss2026}, \cite{MinskyWeiss2015} and the references therein for a broader explanation. We will focus on the stratum of area~1 $\cH(1,1)$ for simplicity, but these can be extended to the full stratum $\widehat{\cH}(1,1)$.

Every translation surface $M$ has a family of singular foliations $\{\Upsilon^\theta\}_{\theta \in [0,\pi)}$ whose leaves are trajectories of the straight-line flow $\Upsilon_t^\theta:M \to M$ in a direction $\theta \in [0,\pi)$.
A \emph{transverse measure} $\nu$ for the foliation in direction $\theta \in [0,\pi)$ is a family of measures $\{\nu_\gamma\}$ supported on curves $\gamma$ transverse to the foliation $\Upsilon^\theta$, satisfying invariance under isotopies that keep the endpoints of $\gamma$ on the leaves of the foliation, as well as the restriction properties of measures.
We will only focus on \emph{non-atomic} transverse measures, that is, the measures $\nu_\gamma$ are finite, regular Borel measures and no $\nu_\gamma$ has atoms.
When we say transverse measure, we mean:
\emph{transverse measure for the horizontal flow} ($\theta=0$).
When $\theta = 0$, the canonical transverse measure is determined by the real 1-form $\rmd y$, and when $\theta = \frac{\pi}{2}$, the canonical transverse measure for the vertical foliation is $\rmd x$.
There is a correspondence between invariant measures for the flow $\Upsilon_t^\theta$ and transverse measures for the foliation $\Upsilon^\theta$. This is due to Katok; see \cite[Proposition~2.3]{ChaikaSmillieWeiss2026} and the references therein.
Essentially, if $\mu$ is a $\Upsilon_t^\theta$-invariant non-atomic finite measure on $M$, then using charts we can decompose $\mu$ as a product of a transverse measure $\nu$ for $\Upsilon^\theta$ and Lebesgue measure along the leaves using the translation structure of $M$:
\begin{equation}\label{eq:measure_transverse_measure}
\mu(A) = \nu(u)\,\ell(h),
\end{equation}
where $A \subset M$ is a sufficiently small rectangle with side $u$ orthogonal to the direction $\theta$ and side $h$ contained in a leaf of the foliation $\Upsilon^\theta$, and $\ell(h)$ is the Euclidean length of the segment $h$.
When $\mu = \mathrm{Leb}$ and $\theta = 0$, we can write $\mu = \rmd x \wedge \rmd y$.
We have the following bijection:
\[
\left\{
\text{non-atomic $\Upsilon_t^\theta$-invariant measures on $M$}
\right\}
\longleftrightarrow
\left\{
\text{non-atomic transverse measures for $\Upsilon^\theta$}
\right\}.
\]
The previous discussion extends to signed invariant measures and signed transverse measures via the Hahn decomposition:
\[
\mu = \mu^+ - \mu^- 
\quad \Longleftrightarrow \quad
\nu = \nu^+ - \nu^-.
\]

Given a transverse measure $\nu$ for $\Upsilon^\theta$, we define a \emph{foliation cocycle}
\[
\beta_\nu \in H^1(M,\Sigma;\R)
\]
by
\[
\beta_\nu([\gamma]) := \int_\gamma \rmd \nu=\nu(\gamma),
\]
for any $[\gamma] \in H_1(M,\Sigma;\Z)$, where $\gamma$ is an oriented representative whose angle measured counter-clockwise with respect to the direction $\theta$ lies in $(0,\pi)$. If the angle lies in $(-\pi,0)$, we set
\[
\beta_\nu([\gamma]) := -\int_\gamma \rmd \nu = -=\nu(\gamma).
\]
Using the identification
\[
H^1(M,\Sigma;\R^2) \simeq H^1(M,\Sigma;\R) \oplus H^1(M,\Sigma;\R),
\]
we defined the map
\[
\nu \longmapsto \beta_\nu \in H^1(M,\Sigma;\R) \oplus 0.
\]
We regard foliation cocycles, as cocycles pointing to the ``horizontal'' period coordinates, this will allows us to obtain ``nice'' interactions with the upper triangular matrices of $\SL(2,\R)$ and the real Rel flow. Let $M\in \cH(1,1)$ be a translation surface. For simplicity, we write $\Upsilon:=\Upsilon^{0}$ its horizontal foliation and denote
\[
C_M^+ := \{\beta_\nu : \nu \text{ is a transverse measure for } \Upsilon\}
\]
and
\[
\mathcal{T}_M := \{\beta_1 - \beta_2 : \beta_1,\beta_2 \in C_M^+\},
\]
the collections of foliation cocycles and \emph{signed foliation cocycles} for $M$, respectively.
We define the \emph{signed mass} of $\beta_\nu \in \mathcal{T}_M$ (for $\nu$ signed) by the cup product
\[
L_M(\beta_\nu) := \int_M \rmd \mu = \int_M \rmd x \wedge \rmd \nu,
\]
where $\mu$ is the measure the identification above and \cref{eq:measure_transverse_measure}.
The foliation cocycles in the collection
\[
\balT{M} := \{\beta \in \mathcal{T}_M : L_M(\beta) = 0\}
\]
are called \emph{balanced foliation cocycles}.

The map $\nu \mapsto \beta_\nu$ is injective if $M$ has no horizontal closed geodesics.
Closed curves give rise to atomic transverse measures, atomic invariant measures and atomic foliation cocycles. This allows different transverse measures to give rise to the same foliation cocycle. Again, we do not consider atomic transverse measures nor atomic foliation cocycles.

The total variation of a foliation cocycle $\beta \in \mathcal{T}_M$ is defined by
\[
|L|_M(\beta) := L_M(\beta^+) + L_M(\beta^-),
\]
where $\beta = \beta^+ - \beta^-$ is obtained by the Hahn decomposition of the signed transverse measure that determined $\beta$.
The transverse measure $\rmd y$ gives rise to the canonical foliation cocycle $\formx{M}$ and 
\[
|L|_M(\formx{M})~=~\Leb(M)=~1.
\] 
The signed conventions imply that for all $\beta \in C^{+}_M$,  then $\beta^{-} = 0$ and $|L|_M(\beta)=L_M(\beta) \ge 0$.

If $h : M \to M$ is a translation equivalence, then for all $\beta \in \mathcal{T}_M$,
\[
L_M(h_*\beta) = \int_M \rmd x \wedge \rmd(h_*\nu) = \int_M \rmd x \wedge \rmd \nu = L_M(\beta),
\]
since $\rmd x$ is invariant under $h$. Likewise $|L|_{M}(h_*\beta)=|L|_{M}(\beta)$. This is important since the tangent space at $M$ is of the form $H^1(S,\Sigma;\R^2)/\Stab(M,f)$ and will be use implicitly in our calculations for orbit closures of \Cref{sec:orbit_closures}.

Given a marking $(M,f)\in \cH_m$, the pullbacks $f^*(\mathcal{T}_M)$ and $f^*(C_M^+)$ define subsets of $H^1(S,\Sigma;\R)$. These do not depend on the representative of $(M,f)$. We denote them by
$\mathcal{T}_{(M,f)}$ and $C^+_{(M,f)}$, respectively.
For $\tilde{\beta} \in \mathcal{T}_{(M,f)}$, we define the signed mass
\[
L_{(M,f)}(\tilde{\beta}) := L_M(f_*\tilde{\beta}).
\]
This is well-defined since all markings are isotopic.
For $(M,f) \in {\cH}_m(1,1)$, we have
\[
f^*(\balT{M})
=
\{\tilde{\beta} \in \mathcal{T}_{(M,f)} : L_{(M,f)}(\tilde{\beta}) = 0\} =: \balT{(M,f)}.
\]
Similarly, the total variation for $\tilde{\beta} \in \mathcal{T}_{(M,f)}$ is defined by
\[
|L|_{(M,f)}(\tilde{\beta}) := L_M((f_*\tilde{\beta})^+) + L_M((f_*\tilde{\beta})^-).
\]
By linearity of the cup product, the maps
\[
\{(M,\beta):M\in \cH, ~\beta \in \cT_M\} \longrightarrow \R, \quad (M,\beta) \longmapsto L_M(\beta),
\]
and
\[
\{((M,f),\widetilde{\beta}):(M,f)\in \cH_m, ~\widetilde{\beta} \in \cT_{(M,f)}\} \longrightarrow \R, \quad ((M,f),\tilde{\beta}) \longmapsto L_{(M,f)}(\tilde{\beta})
\]
are continuous.
However, the total variation is only semicontinuous: if $(M_i,\beta_i) \to (M_\infty,\beta_\infty)$, then
\[
|L|_{M_\infty}(\beta_\infty) \leq \liminf_{i\to\infty} |L|_{M_i}(\beta_i).
\]
See \cite[Corollary~4.4]{ChaikaSmillieWeiss2026}. This is an inconvenience for carrying calculations in the limit. To solve this issue, we do arguments in the marked stratum $\cH_m$ and use a norm $\norm{\cdot}$ on the tangent space $H^1(S,\Sigma;\R^2)$ that varies continuously (and defines a distance in $\cH$) with respect to the topology of the period coordinates. This is the case of the proof of \Cref{prop:generic_points_for_rel_trem_m} or \Cref{lem:approx_by_nue}. 

If $M \in \cH(1,1)$ has no horizontal closed geodesics, then the flow $\Upsilon_t$ has at most two ergodic invariant probability measures. Hence $C_M^+$ is a convex cone with at most two extremal rays. We denote the set of extremal rays by $C_M^{+,\mathrm{erg}}$.

Let $a \ge 0$. Then, the sets
\[
\{(M,\beta) : M \in \cH(1,1),\ \beta \in C_M^+,\ L_M(\beta)=a\}
\quad
\text{and}
\quad
\{(M,\beta) : M \in \cH(1,1),\ \beta \in \balT{M},\ |L|_M(\beta) \le a\}
\]
are closed. Their lifts to the marked stratum are closed as well.

\subsection{Tremor maps}

Given $(M,f) \in \widehat{\cH}_m(1,1)$ and $\widetilde{\beta} \in \cT_{(M,f)} \subset H^1(S,\Sigma;\R)$,
let
\[
\Psi_t^{(M,f,\widetilde{\beta})} : D \longrightarrow \widehat{\cH}_m(1,1)
\]
be a solution of the ODE
\[
\Psi_0^{(M,f,\widetilde{\beta})} = (M,f),
\quad
\frac{d}{dt}\Psi_t^{(M,f,\widetilde{\beta})}
=
\widetilde{\beta} \oplus 0.
\]
The solution is unique and has a maximal domain of definition
$D := D((M,f),\widetilde{\beta})$.
It was shown in \cite{ChaikaSmillieWeiss2026} that for all $(M,f) \in \widehat{\cH}_m(1,1)$ and all $
\widetilde{\beta} \in \cT_{(M,f)}$,
the domain of definition is of the form
\[
D((M,f),\widetilde{\beta}) = \R.
\]
We define the tremor map 
\[
\trem_{\widetilde{\beta}}(M,f)
:=
\Psi_1^{(M,f,\widetilde{\beta})}.
\]
By uniqueness of solutions, there is an $\R$-action:
for every $s \in \R$,
\[
\trem_{s\widetilde{\beta}}(M,f)
=
\Psi_s^{(M,f,\widetilde{\beta})}.
\]
In period coordinates, for every $\gamma \in H^1(S,\Sigma;\R^2)$,
\[
\holx{\trem_{\widetilde{\beta}}(M,f)}{\gamma}
=
\holx{(M,f)}{\gamma}
+
\widetilde{\beta}(\gamma)
\quad
\text{and}
\quad
\holy{\trem_{\widetilde{\beta}}(M,f)}{\gamma}
=
\holy{(M,f)}{\gamma}.
\]
Moreover, area of the marked surfaces $\Psi_t^{(M,f,\widetilde{\beta})}$
is constant in $t$, since the the tremor map if a deformation along the horizontal foliation of the underlying translation surface. 
Additionally, for
\[
\widetilde{\beta} = s\,f^*\formy{M},
\]
the previous discussion implies that for $(M,f) \in \cH_m$ (area 1),
\[
\trem_{s\,f^*\formy{M}}(M,f)
=
(u_sM,\phi_{u_s}\circ f),
\]
where $u_s=
\begin{pmatrix}
1 & s\\
0 & 1
\end{pmatrix}$ and $\phi_{u_s}$ is the corresponding affine comparison map.

The group $\Mod(S,\Sigma)$ acts equivariantly on both factors of
\[
\widehat{\cH}_m(1,1)\times H^1(S,\Sigma;\R^2)
\]
with respect to the developing map and preserves area.
Hence, for $M \in {\cH}(1,1)
$ and $\beta \in \cT_M$,
we denote by $\trem_\beta M \in {\cH}(1,1)$,
the projection of
$\trem_{f^*\beta}(M,f)\in {\cH}_m(1,1)$.

By standard properties of ODEs, the tremor map
\[
\mathfrak{T}_m
:
\{
((M,f),\widetilde{\beta})
:
(M,f)\in {\cH}_m(1,1),
\
\widetilde{\beta}\in \cT_{(M,f)}
\}
\longrightarrow
{\cH}_m(1,1),
\quad
((M,f),\widetilde{\beta})
\longmapsto
\trem_{\widetilde{\beta}}(M,f)
\]
is continuous where defined.
Similarly, the map
\[
\mathfrak{T}
:\{
(M,{\beta})
:
M\in {\cH}(1,1),
\
{\beta}\in \cT_{M}
\}
\longrightarrow
{\cH}(1,1),
\quad
(M,\beta)
\longmapsto
\trem_\beta M
\]
is continuous where defined.

In the marked stratum ${\cH}_m(1,1)$, we have a group action law. 
Suppose that
\[
(M,f)\in {\cH}_m(1,1),
\qquad
\widetilde{\beta}_1\in \cT_{(M,f)}
\quad
\text{and}
\quad
\widetilde{\beta}_2
\in
\cT_{\trem_{\widetilde{\beta}_1}(M,f)}.
\]
In \cite[Proposition~4.14]{ChaikaSmillieWeiss2026} and their discussion before it, they show that the $\cT_{(M,f)}$ and $\cT_{\trem_{\widetilde{\beta}_1}(M,f)}$ have a natural identification. Thus, by abuse of notation there exists $\widetilde{\beta}_2 \in \cT_{(M,f)}$ such that
\[
\trem_{\widetilde{\beta}_1+\widetilde{\beta}_2}(M,f)
=
\trem_{\widetilde{\beta}_2}
\Bigl(
\trem_{\widetilde{\beta}_1}(M,f)
\Bigr).
\]
By definition of tremors and equivariance of the $\Mod(S,\Sigma)$-action, we obtain
\[
\trem_{\beta_2}\trem_{\beta_1}M
=
\trem_{\beta_1+\beta_2}M,
\]
for
$\beta_2 \in \cT_{\trem_{\beta_1}M}$,
and the corresponding cocycles
$\beta_1,\beta_2 \in \cT_M$.
Moreover, these identifications preserve signed mass and total variation:
\[
L_M(\beta_2)
=
L_{\trem_{\beta_1}M}(\beta_2),
\quad
\text{and}
\quad
|L|_M(\beta_2)
=
|L|_{\trem_{\beta_1}M}(\beta_2).
\]

\subsection{Interaction with upper triangular matrices and real Rel.}

For
\[
p=
\begin{pmatrix}
a & b\\
0 & a^{-1}
\end{pmatrix}
\in P,
\]
we obtain identifications of
$\cT_M$ and $\cT_{pM}$,
since the action of matrices in $P$ is associated to affine comparison maps that preserve the horizontal foliation. Similarly, the real Rel flow comes equipped with affine map that preserve the horizontal foliation. Denote these maps by
\[
\phi_p : M \longrightarrow pM
\quad
\text{and}
\quad
\phi_t : M \longrightarrow \Rel_t M
\]
and the corresponding identification of signed foliation cocycles
\[
\phi_p^* : \cT_M \longrightarrow \cT_{pM}
\quad
\text{and}
\quad
\phi_t^* : \cT_M \longrightarrow \cT_{\Rel_t M}.
\]
These identification imply for $\beta\in \cT_M$ the relations
\[
\begin{array}{@{}r@{\;}c@{\;}l@{\qquad}c@{\qquad}r@{\;}c@{\;}l@{}}
L_M(\beta)
&=&
a\,L_{pM}(\phi_p^*\beta),
&
&
|L|_M(\beta)
&=&
a\,|L|_{pM}(\phi_p^*\beta),
\\[0.5em]
L_M(\beta)
&=&
L_{\Rel_t M}(\phi_t^*\beta)
&
\text{and}
&
|L|_M(\beta)
&=&
|L|_{\Rel_t M}(\phi_t^*\beta).
\end{array}
\]
For simplicity, we often write
$\beta = \phi_p^*\beta$ or
$\beta = \phi_t^*\beta$,
although these cocycles belong to different surfaces. 
Suppose that
$\Rel_t M$
is defined,
$\beta \in \cT_M$,
and $p \in P$.
Then $\Rel_t\trem_\beta M$
is defined, and 
\[
p\Rel_t\trem_\beta M
=
\trem_{a\beta}\Rel_{at}pM.
\]

A useful property for proving statements using period coordinates is the tremor comparison homeomorphism established in \cite[Proposition~5.13]{ChaikaSmillieWeiss2026}.

\begin{thm}[Tremor comparison homeomorphism (TCH)]
Let $(M,f)\in {\cH}_m(1,1)$
be a marking and let $\beta_\nu=f_*\widetilde{\beta}\in \cT_M$ be a foliation cocycle corresponding to a transverse measure $\nu$.
Denote by
\[
(M_t,f_t)
:=
\trem_{\widetilde{\beta}}(M,f)
\in
{\cH}_m(1,1).
\]

If $f_t : S \longrightarrow M_t$
is a map representing $(M_t,f_t)$, then there exists a unique homeomorphism (the TCH)
\[
h_t : M \longrightarrow M_t
\]
which is isotopic to $f_t\circ f^{-1}$,
preserves the horizontal foliation and satisfies
\[
\holx{M_t}{h_t(\gamma)}
=
\holx{M}{\gamma}
+
t\int_\gamma \rmd\nu
\quad
\text{and}
\quad
\holy{M_t}{h_t(\gamma)}
=
\holy{M}{\gamma},
\]
for every piecewise smooth path $\gamma$ connecting two points in $M$.
\end{thm}

The following lemma is a special case for foliation cocycles of surfaces belonging to the orbifold locus $\cE \subset \cH(1,1)$

\begin{lem}\label{lem:balT_decomposition}
Let $T \in \cH(0)$ have no horizontal closed geodesics and let $M \in \cE(T)$ have non-ergodic horizontal flow. If $\beta \in \balT{M}$ with $|L|_M(\beta)=a>0$, then
\[
\beta=\beta_1-\beta_2
\]
for some distinct $\beta_1,\beta_2 \in C^{+,erg}_M$ with $L_M(\beta_1)=L_M(\beta_2)=a/2$.

If $\beta' \in \mathcal{T}_M$ satisfies $L_M(\beta') = c \in \R$, then $\beta' - c \formy{M} \in \balT{M}$ and
\[
 |L_M(\beta' - c \formy{M})| \le |L_M(\beta')|.
\]
\end{lem}

\begin{proof}
Write $\beta = \beta^+ - \beta^-$ with $\beta^\pm \in C^+_M$. Since the horizontal flow on $M$ has exactly two ergodic invariant measures, $C^+_M$ is generated by $\beta_1, \beta_2 \in C^{+,erg}_M$, which we normalize so that $L_M(\beta_i)=a/2$. Thus $\beta^\pm$ are nonnegative combinations of $\beta_1,\beta_2$. We can write
\[
\beta = e_1\beta_1 + e_2\beta_2.
\]
The condition $L_M(\beta)=0$ implies $e_1 = -e_2$. After relabeling, we may assume $e_2 < 0$ and write $e = e_1 > 0$, so that
$\beta = e(\beta_1 - \beta_2)$.
Since $|L|_M(\beta)=a$ and $L_M(\beta_i)=a/2$, we obtain $e=1$.

We prove the last statement. Without loss of generality, assume that $\Leb(M)=1$. Since $\mathcal{T}_M$ is generated by two positive foliation cocycles, we may write
\[
\beta' = b_1\beta'_1 + b_2\beta'_2
\quad \text{and} \quad
\formy{M}= \frac{1}{2}\beta'_1 + \frac{1}{2}\beta'_2,
\]
where $\beta'_i \in C^{+,erg}_M$ for $i=1,2$. For convenience, we normalize so that
\[
L_M(\beta'_i)=1.
\]
Write
\[
c = L_M(\beta') = b_1+b_2.
\]
By linearity of $L_M$, it follows that
\[
L_M(\beta' - c\,\formy{M})=0
\quad 
\text{hence}
\quad
\beta' - c\,\formy{M} \in \balT{M}.
\]
Moreover,
\[
\beta' - c\,\formy{M}
=
\frac{b_1-b_2}{2}\beta'_1 - \frac{b_1-b_2}{2}\beta'_2,
\]
so
\[
|L|_M(\beta' - c\,\formy{M})
=
|L|_M\left(\frac{b_1-b_2}{2}\beta'_1 - \frac{b_1-b_2}{2}\beta'_2\right)
=
|b_1-b_2|.
\]
Therefore,
\[
|L|_M(\beta' - c\,\formy{M}) = |b_1-b_2| \le |b_1|+|b_2| = |L|_M(\beta').
\]
\end{proof}

\subsection{Renormalization}
The result below follows \cite[Proposition~3.5]{ChaikaSmillieWeiss2026}, but yields a stronger statement: there exists a universal sequence $t_j$ valid for all $M \in \cE(T)$ whose horizontal flow is not uniquely ergodic. The proof adapts their argument essentially verbatim, with additional explicit calculations.
\begin{lem}\label{lem:renormal_on_fiber}
Let $T \in \cH(0)$ be a torus with no horizontal closed geodesics.
Then there exist a sequence $t_j \to \infty$ and a compact set $K \subset \cH(0)$ such that $g_{-t_j}T \in K$ for all $j$.

Let $\{t_{j_k}\}$ be a subsequence along which $g_{-t_{j_k}}T$ converges. For every $M \in \cE(T)$ whose horizontal flow is not ergodic and every $\eps>0$, there exists $\widetilde{t}>0$ such that for all $t_{j_k} \ge \widetilde{t}$,
\[
g_{-t_{j_k}} M =
(g_{-t_{j_k}}T)
\#_{J_{{j_k}}}
(g_{-t_{j_k}}T),
\]
with
\[
|\holx{g_{-t_{j_k}}T}{J_{j_k}}| + |\holy{g_{-t_{j_k}}T}{J_{j_k}}| < \eps.
\]

If the horizontal flow on $M$ is minimal, then there exist segments $I_{j_k} \subset T$ such that
\[
M = T \#_{I_{j_k}} T,
\qquad
|\holx{T}{I_{j_k}}| + |\holy{T}{I_{j_k}}| \to \infty \quad \text{as } t_{j_k} \to \infty,
\]
where 
\[
\holx{T}{I_{j_k}} = e^{t_{j_k}} \holx{g_{-t_{j_k}}T}{J_{j_k}},
\qquad
\holy{T}{I_{j_k}} = e^{-t_{j_k}} \holy{g_{-t_{j_k}}T}{J_{j_k}}.
\]
\end{lem}

\begin{rmk}
We emphasize that the sequence $t_j$ depends only on $T$ and is independent of $M$. Only $\widetilde{t}$ depends on $M$ and $\eps$. For all sufficiently large $j$, we can represent $g_{-t_j}M$ as a connected sum of two tori glued along a geodesic segment that is arbitrarily short.
\end{rmk}

\begin{proof}
    Without loss of generality, we may assume that $M$ and $T$ are normalized as in \Cref{sec:geom_interpretation} and \Cref{lem:change_coordinates}. Let $\alpha \in (0,1)$ be the irrational defined in \cref{eq:normal_lattice}. Let $\alpha = [a_1,a_2,\dots]$ be its continued fraction expansion and let $p_j/q_j$ be its best approximants.  
Let $T_j = g_{-t_j}T$ be the sequence of tori with $t_j = \log q_j$ and
\[
g_{-t_j} =
\begin{pmatrix}
\frac{1}{q_j} & 0 \\
0 & q_j
\end{pmatrix}.
\]

The lattice defining $T_j= \R^2 /\Lambda_j$ is
\begin{equation}
\Lambda_j 
= \myspan\{(1, (-1)^j q_j\norm{q_j\alpha}),
(q_{j-1}/q_j, (-1)^{j-1} q_j\norm{q_{j-1}\alpha})\},
\label{eq:coor_norma}
\end{equation}
where we used the identity $q_j\alpha - p_j = (-1)^j\norm{q_j\alpha}$.
By the theory of continued fractions, we have the uniform lower bound
\[
\frac{1}{2} < \frac{a_j}{a_j + 1} < \frac{q_j}{q_j + q_{j-1}} < q_j \norm{q_{j-1}\alpha} < 1.
\]

Hence, for all $j$, every closed geodesic in $T_j$ has length greater than $\frac{1}{2}$.  
Let $K \subset \cH(0)$ be the set of tori for which the shortest closed geodesic has length at least $\frac{1}{2}$. Then $K$ is compact.

We split the remainder of the proof into two cases.

\setcounter{case}{0}
\begin{case}[{$M$} is not minimal]
By \Cref{prop:non_minimal_surfaces}, there exists a polygonal representation $M = T \#_I T$ with a horizontal segment $I \subset T$.  
The affine map corresponding to $g_{-t_j}$ implies that
\[
M_j = g_{-t_j}M = T_j \#_{J_j} T_j,
\]
with
\[
\hol{T_j}{J_j} = \left(\frac{x}{q_j}, 0\right),
\]
where $\hol{T}{I} = (x,0)$. This proves the claim in this case.
\end{case}

\begin{case}[{$M$} is minimal]
We argue as in \cite[Proposition~3.5]{ChaikaSmillieWeiss2026}.
Let $\cM_g$ be the moduli space of Riemann surfaces of genus $g$ and let $\overline{\cM}_g$ be its Deligne-Mumford compactification.
Fixing any subsequence of $t_j$  and passing through a further subsequence (which we still denote by $t_j$), we may assume that the projections of $M_j = g_{-t_j}M$ converge to a stable curve $Y \in \overline{\cM}_2$ and that $T_j$ converges to a non-degenerate torus $Y' \in \cM_1$, since the compact set $K$ projects to a compact set $K' \subset \cM_1$.

Since $Y'$ is a torus, the limit $Y$ has positive area. By \cite[Theorem~1.4]{McMullen2013}, if $Y^*$ denotes the smooth part of $Y$, then $Y^*$ has two connected components because the horizontal flow on $M$ is not uniquely ergodic.  
Thus, $Y$ is the connected sum of two copies of $Y'$ at a point.
    
The previous argument implies that we can write
\[
M_j = T_j \#_{J_j} T_j,
\]
where $J_j \subset T_j$ is a segment with $|J_j| \to 0$ as $t_j \to \infty$. Hence, there exists $\widetilde{t} > 0$ such that
\[
|\holx{T_j}{J_j}| + |\holy{T_j}{J_j}| < \eps \quad \text{for all }~t_j > \widetilde{t}.
\]

By \Cref{prop:non_minimal_surfaces}, we have that $\holy{T_j}{J_j} \neq 0$. The affine map induced by $g_{t_j}$ maps the segment $J_j$ to a segment $I_j \subset T$. This implies that
\[
M = T \#_{I_j} T.
\]

Denote $x_j = \holx{T}{I_j}$ and $y_j = \holy{T}{I_j}$. Then
\[
\begin{split}
\eps &> |\holx{T_j}{J_j}| + |\holy{T_j}{J_j}|\\
&= \frac{|x_j|}{q_j} + |y_j| q_j.
\end{split}
\]

We claim that
\[
|x_j|+|y_j| = |\holx{T}{I_j}| + |\holy{T}{I_j}| \longrightarrow \infty \quad \text{as }~t_j \to \infty.
\]

By contradiction, suppose that there exists $C > 0$ such that $|x_j| + |y_j| \le C$ for all $j$. The set of holonomies of saddle connections on $M$ is discrete. Therefore, the sequence $\{I_j\}$ is eventually constant after passing to a subsequence.

Dividing by $q_j$, we obtain that $|y_j| < \eps/q_j \to 0$ as $j \to \infty$. Hence the sequence $\{I_j\}$ is eventually constant and horizontal. This contradicts the minimality of $M$ by \Cref{prop:non_minimal_surfaces}.
\end{case}

\end{proof}

We will use the following result from \cite{ChaikaSmillieWeiss2026} in a form adapted to our setting.

\begin{thm}[{\cite[Proposition 3.5]{ChaikaSmillieWeiss2026}}] \label{thm:divergence_nue}
    Let $T \in \cH(0)$ be a torus with no horizontal closed geodesics. Suppose that the horizontal flow on $M = T \#_I T \in \cE(T)$ is minimal but not uniquely ergodic. Then the following holds.
    \begin{enumerate}
        \item \label{item:csw_renormalization_1} There exists a sequence of segments $I_j \subset T$ such that $M = T \#_{I_j} T$,
        \[
        |x_j|=|\holx{T}{I_j}| \to \infty \quad \text{and} \quad y_j = \holy{T}{I_j} \longrightarrow 0 \quad \text{as }~j\to \infty.
        \]
    \item \label{item:csw_renormalization_2} If $\mu$ is an invariant ergodic probability measure on $M$ for the horizontal flow, there exists a sequence of connected components 
    \[
    A_j \subset M \setminus I_j \cup \iota(I_j)
    \]
    such that the normalized 
    restriction $\mu_j$ of $\Leb$ to $A_j$ converges to $\mu$ in the weak-$*$ topology of probability measures on $M.$
    \item \label{item:csw_renormalization_3} If $\nu$ and $\nu_j$ are the transverse measures corresponding to the measures $\mu$ and $\mu_j$. Letting $\beta_{\nu_j}, ~\beta_{\nu}$ be the corresponding foliation cocycles in $H_1(M,\Sigma;\R)$, then 
    \[
    \beta_{\nu_j} \longrightarrow \beta_{\nu}.
    \]
    \end{enumerate}
\end{thm}

\Cref{item:csw_renormalization_1} is proved as Claim~2 in the proof of \Cref{lem:renormal_on_fiber}.  
\Cref{item:csw_renormalization_2,item:csw_renormalization_3} follow verbatim from \cite[Proposition~3.5]{ChaikaSmillieWeiss2026}.

\section{Equidistribution of real Rel trajectories}\label{sec:measure_theoretical}

In this section, we study invariant measures for the real Rel flow and prove equidistribution results.
We begin by introducing a family of surfaces.

\subsection{Real Rel trajectories on modular fibers}

Let $M = (M,x_1,x_2) \in \cH(1,1)$ be a translation surface with marked singularities $x_1$ and $x_2$. We say that $M$ is a \emph{translation $d$-fold branched cover} (for short, branched cover) of a torus
\[
T = (T,z_1,z_2) \in \cH(0,0)
\]
with two distinct marked points $z_1 \neq z_2$ if there exists a map
\begin{equation}\label{eq:map_covering}
\pi = \pi_{M,T} : M \to T
\end{equation}
that is a translation in local coordinates, maps the singularities of $M$ to the marked points of $T$ and whose restriction
\[
\pi\big|_{M \setminus R} : M \setminus R \longrightarrow T \setminus \{z_1,z_2\}
\]
is a $d$-fold covering map. We write $R = \pi^{-1}(\pi(\{x_1,x_2\}))$ for the ramification points.

Since tori are homogeneous surfaces, we may always assume that the first marked point is $z_1=0$.

Consider the map
\begin{equation}\label{eq:forgetful_map}
F : \cH(0,0) \longrightarrow \cH(0),
\qquad
(T,0,z) \longmapsto (T,0),
\end{equation}
that forgets the second marked point. This is a continuous map since it can be thought as the forgetful map of the second coordinate of the isomorphism
\[
\cH(0,0) \simeq \left((\SL(2,\R) \ltimes \R^2) / (\SL(2,\Z) \ltimes \Z^2) \right) \setminus ((\SL(2,\R) / \SL(2,\Z)) \ltimes \{0\}).
\]
Denote by $\cF_d(T)$ the collection of translation surfaces in $\cH(1,1)$ which are $d$-fold branched covers of a torus in
\[
F^{-1}((T,0)) \subset \cH(0,0).
\]
Following \cite{Schmoll2005}, we refer to the set $\cF_d(T)$
as a \emph{modular fiber}.

Define also
\[
\Pi_T : \cF_d(T) \longrightarrow T \setminus \{0\},
\qquad
(M,x_1,x_2) \longmapsto \pi(x_2),
\]
which assigns $M \in \cF_d(T)$ to the second point of the base with the branched cover in \eqref{eq:map_covering}.

The notation above is inspired by \cite{Schmoll2005}. We replace $\bbT=\R^2/\Z^2$ by a general flat torus $T \in \cH(0,0)$. Instead of writing $\cF_d(T)(1,1) \subset \cH(1,1)$, we abbreviate the notation to $\cF_d(T)$. See also \cite[\S~3]{EskinMasurSchmoll2003}.

The map $\Pi_T$ is a covering map of finite degree. 
\[
z \in T \setminus \{0\}.
\]
The fiber $\Pi_T^{-1}(z)$ for $z\in T$ consists of translation surfaces $M \in \cH(1,1)$ equipped with a $d$-fold branched cover of $(T,0,z)$. By covering theory, there are only finitely many such coverings up to topological type and after pulling back the $1$-form $\rmd z$ on $T$, there are still only finitely many possibilities. The exact degree of $\Pi_T$ was calculated in \cite[Corollary~3.3]{EskinMasurSchmoll2003}.

In \cite{EskinMasurSchmoll2003}, the set $\cM_d(1,1) \subset \cH(1,1)$ is the union 
\[
\cM_d(1,1) = \bigcup_{T \in \cH^{\left(1/d\right)}(0)}\cF_d(T),
\]
where $\cH^{\left(1/d\right)}(0)$ is the collection of tori of area $1/d$.
In \cite[Lemma~2.1]{EskinMasurSchmoll2003},  it was prove that $\cM_d(1,1)$ is closed and $\SL(2,\R)$-invariant.
To simplify notation, denote by
\begin{equation}\label{eq:tiny_fiber_covering}
\pi_T : \cF_d(T) \longrightarrow F^{-1}((T,0)) \subset \cH(0,0),
\qquad
M \longmapsto \pi_{M,T}(M) = (T,0,z),
\end{equation}
the map that sends each $d$-fold covering surface $M \in \cF_d(T)$ to the base it covers, together with its marked points. 
This is a covering map and can be seen as the restriction $p|_{ \cF_d(T) }$ to the fiber $ \cF_d(T) =  \cM_d(1,1) \cap F^{-1}((T,0))$ of the covering map
\begin{equation}\label{eq:big_fiber_covering}
p : \cM_d(1,1) \longrightarrow \cH(0,0)
\end{equation}
of \cite[Lemma~2.2]{EskinMasurSchmoll2003}.

The fact that $\cF_d(T)$ is connected follows from \cite[Theorem~2]{Schmoll2005}.
The collection $\cF_d(T)$ is closed as a subset of $\cH(1,1)$ and by adding finitely many nodal surfaces and surfaces in $\cH(2)$, it admits a compactification. The number of points in this compactification is proved in \cite[eq.~(4)]{Schmoll2005}. For this reason, we will refer to $\cF_d(T) \subset \cH(1,1)$ as a translation surface, even though the ambient space $\cH(1,1)$ does not contain the singularities required in the formal definition of a translation surface.

When $d = 2$, we write 
\[
\cE(T) := \cF_{2}(T)
\]
following the notation of \cite{ChaikaSmillieWeiss2026} and \cite{BainbridgeSmillieWeiss2022} where $\cE = \cE_4 \subset \cH(1,1)$ is the locus $\cM_2(1,1)$.
The families $\cM_d(1,1)$ are examples of rank-one loci introduced by \cite{Wright2015} and related to the eigenform loci of real multiplication with square discriminant $D = d^2$. The later were introduced in \cite{McMullen2007}, see \cite[\S~7]{BainbridgeSmillieWeiss2022} for more details.

We are now able to state the following equidistribution result.

\begin{prop}\label{prop:generic_points_for_rel_trem_m}
Let $T \in \cH(0)$ be a torus with no horizontal closed geodesics. Let $M \in \cF_d(T)$ be a surface, 
such that $\Rel_t M$ is defined for all $t\ge 0$. For any $\beta \in C^+_M$ the surface $\trem_\beta M$ is a generic point for $\mu_{u_{s_0}T}$, where $s_0=L_M(\beta)$.
\end{prop}
In \cite[Proposition~8.1]{ChaikaSmillieWeiss2026}, it was proved that $\trem_\beta M \notin \cM_d(1,1)$ for every $M \in \cF_d(T)$ and every foliation cocycle $\beta \in \cT_M$ with $\beta \neq c\formy{M}$ for all $c \in \R$. 

\Cref{prop:generic_points_for_rel_trem_m} states that the trajectories
\[
\{\Rel_t \trem_\beta M : t \ge 0\}
\]
always equidistribute with respect to some invariant probability measure, even if the support of this measure does not contain the trajectory.
Also, it implies the following.

\begin{cor} \label{cor:equidistribution_balance_tremors}
Let $T\in \cH(0)$ be a torus with no horizontal closed geodesics. For every
$M\in \cF_d(T)$
and every $\beta\in \balT{M}$, the surface $\trem_\beta M$ is generic for $\mu_T$ with respect to the real Rel flow.
\end{cor}

We will prove \Cref{prop:generic_points_for_rel_trem_m} and \Cref{cor:equidistribution_balance_tremors}  in \Cref{subsec:proof_of_generic_for_rel_trem_m} \cpageref{proof:prop:generic_points_for_rel_trem_m,proof:cor:equidistribution_balance_tremors} respectively.

\subsection{Proof of \texorpdfstring{\Cref*{thm:2:problem:2}}{}} \label{sec:proof:thm:2:problem:2}

Without loss of generality, assume that $M$ has area~1. We can write
\[
\trem_\beta M = \trem_{\beta'} \, u_{s_0} M,
\]
where $s_0 = L_M(\beta)$ and
\[
\beta' = \beta - s_0 \, \formy{u_{s_0}M} \in \balT{u_{s_0}M}.
\]
Here we use the identification between $\cT_M$ and $\cT_{u_{s_0}M}$ ($\balT{M}$ and $\balT{u_{s_0}T}$) induced by the affine map corresponding to the action of $u_{s_0}$. By \Cref{cor:equidistribution_balance_tremors}, we obtain
\[
\eta^{\trem_\beta M}_t
=
\eta^{\trem_{\beta'} u_{s_0}M}_t
\longrightarrow
\mu_{u_{s_0}T}.
\]

If $\beta \in \cT_M$ is nontrivial and not a multiple of the cocycle $\formy{M}$, then
\[
\Rel_t \trem_\beta M \notin \cF_d(u_{s_0}T)
\quad \text{for all } t \ge 0.
\]
This follows from the fact that $\cF_d(u_{s_0}T)$ is $\Rel$-invariant, while the holonomy of the closed geodesics on $\trem_\beta M$ does not coincide with that of $M$.

\subsection{Properties of Rel on modular fibers}
We need the following results in preparation for the proof of \Cref{prop:generic_points_for_rel_trem_m} and \Cref{cor:equidistribution_balance_tremors}.

By \cite[Theorem~2]{Schmoll2005}, the Veech group of $\cF_d(T)$ is a lattice isomorphic to $g\SL(2,\Z)g^{-1}$, where $g \in \SL(2,\R)$ and $\Lambda = g\Z^2$ is the lattice defining $T$. Hence we have:

\begin{thm} \label{thm:rel_modular_fibers}
Let $T \in \cH(0)$ be a torus, $d \ge 2$ be an integer and $\mu_T$ be the measure on $\cF_d(T) \subset \cH(1,1)$ which is induce by the finite covering map
\[
\Pi_T : \cF_d(T) \longrightarrow T\setminus\{0\}.
\]
Then, the measure $\mu_T$ is finite, after rescaling assume it is a probability measure.
Moreover, every trajectory of the real Rel flow in $\cF_d(T)$ is either
\begin{enumerate}[label=(\alph*)]
    \item periodic. This occurs if and only if $T$ is horizontally periodic;
    
    \item dense and equidistributed with respect to the unique invariant probability measure $\mu_T$.
\end{enumerate}
\end{thm}
\begin{proof}
By trajectories, we mean orbits that are defined for all times in an unbounded interval.

For a given $M \in \cF_d(T)$, there exists an open interval
\[
(-\eps,\eps) \subset \R
\]
such that for all $t \in (-\eps,\eps)$, $\Rel_t M$ is defined.
Since $\Rel_t M$ is obtained by a surgery that fixes the first singularity and moves the second singularity horizontally, by taking $\eps>0$ smaller if necessary we can find $d$-fold covering maps
\[
\pi_t : \Rel_t M \to (T,0,z+t)
\]
such that
\[
\{z+(t,0) : t \in (-\eps,\eps)\} \subset T \setminus \{0\}
\]
is a horizontal geodesic.
This shows that
\[
\Rel_t M \in \cF_d(T) \quad \text{for all }~ t \in (-\eps,\eps).
\]

Since $M \in \cF_d(T)$ is arbitrary and $\cF_d(T)$ is closed, it follows that
\[
\Rel_t M \in \cF_d(T)
\]
whenever $\Rel_t M$ is defined.
Moreover, the real Rel trajectories coincide with the trajectories of the horizontal flow in $\cF_d(T)$ with respect to the $1$-form $\Pi_T^*(\rmd z)$. Since the Veech group of $\cF_d(T)$ is a lattice by \cite[Theorem~2]{Schmoll2005},  the real Rel trajectories (horizontal trajectories) of all surfaces (points) are either periodic, or are dense and equidistribute with respect to a unique invariant probability measure $\mu_T$.

Let $\nu_T$ be the normalized Haar measure on $T$. Define
\[
\mu'_T(U) := \frac{1}{\widetilde{d}} \int_{T\setminus\{0\}}\#(U \cap \Pi_T^{-1}(z) ) \rmd\nu_T(z),
\]
where $\widetilde{d}$ is the degree of the covering map $\Pi_T: \cF_d(T) \to T\setminus\{0\}$, see \cite[Corollary~3.3]{EskinMasurSchmoll2003}.
It follows that $\mu'_T$ defines a probability measure on $\cF_d(T)$ and is invariant under the real Rel flow:
\[
\begin{split}
    \mu'_T(\Rel_tU) & = \frac{1}{\widetilde{d}} \int_{T\setminus\{0\}}\#(\Rel_t U \cap \Pi_T^{-1}(z) ) \rmd\nu_T(z)\\
    & = \frac{1}{\widetilde{d}} \int_{T\setminus\{0\}}\#(\Rel_t U \cap \Pi_T^{-1}(\Upsilon_t z) ) \rmd\nu_T(z) \\
    & = \frac{1}{\widetilde{d}} \int_{T\setminus\{0\}}\#(\Rel_t U \cap \Rel_t\Pi_T^{-1}( z) ) \rmd\nu_T(z) \\    
    & = \frac{1}{\widetilde{d}} \int_{T\setminus\{0\}}\#( U \cap \Pi_T^{-1}( z) ) \rmd\nu_T(z) \\
    & = \mu'_T(U) 
\end{split}
\]
for all $t $ such that $\Rel_tU$ is defined. 
This implies that $\mu_T = \mu'_T$.
\end{proof}

We call $\mu_T$ the \emph{fiber probability measure}, that is, the normalized natural measure on $\cF_d(T)$ given by \Cref{thm:rel_modular_fibers}. This measure is induced by the affine structure of the full Rel leaves. 

The following result shows that according to $\mu_T$, the horizontal straight line flow on a generic surface $M \in \cF_d(T)$ is uniquely ergodic, provided the torus $T$ has no horizontal closed geodesics.

\begin{thm} \label{thm:unique_ergodicity_generic}
Let $T \in \cH(0)$ be an arbitrary torus and $d \ge 2$ be an integer. Let $\mu_T$ be the probability measure on $\cF_d(T)$ of  \Cref{thm:rel_modular_fibers}. Then,

\begin{enumerate}[label=(\alph*)]
     \item If the horizontal straight-line flow on $T$ is minimal, then the horizontal flow on $\mu_T$-almost every surface $M \in \cF_d(T)$ is uniquely ergodic.
     \item The horizontal flow on a surface $M \in \cF_d(T)$ is periodic if and only $T$ is horizontally periodic.
\end{enumerate}
\end{thm}

\begin{proof}
The proof of (b) follows from covering arguments and the fact that the covering maps we are considering are translations in charts. Consequently, straight-line trajectories are preserved by the projection: a periodic trajectory in a given direction on the covering surface projects to a periodic trajectory in the same direction on the base.

We prove (a) as follows: we recall Masur's criterion for unique ergodicity, state \Cref{claim:1_proof_ue_modularfibers}, deduce (a) and finally prove \Cref{claim:1_proof_ue_modularfibers}.

Masur's criterion for unique ergodicity of the horizontal straight-line flow (see \cite[Theorem~5.1.1]{Masur_Athreya_Book}) states the following.

Let $M \in \cH$ and let
\[
\operatorname{proj} : \cH \to \cM_2
\]
be the projection to the moduli space of Riemann surfaces of genus $2$. Suppose that the Teichm\"uller geodesic
\[
\{ X_t = \operatorname{proj}(g_t M) : t > 0 \}
\]
is non-divergent, that is, there exist a sequence $t_n \to \infty$ and a compact set $C \subset \cM_2$ such that
\[
\operatorname{proj}(g_{-t_n} M) \in C.
\]
If the horizontal flow on $M$ is minimal, then it is uniquely ergodic.

\begin{claimspec}{$\dagger$}\label{claim:1_proof_ue_modularfibers}
For every $\eps > 0$ there exists a compact set
\[
K \subset \cH(1,1)
\]
such that
\begin{equation} \label{eq:measure_returning_points}
\mu_T\bigl(\{M \in \cF_d(T) : \forall t_0 > 0\ \exists t \ge t_0,\ g_{-t} M \in K\}\bigr) > 1 - \eps.
\end{equation}
\end{claimspec}

Now we prove \Cref{thm:unique_ergodicity_generic}, part (a).
Let $\eps > 0$ and let $K \subset \cH(1,1)$ be as in \Cref{claim:1_proof_ue_modularfibers}. Then
\[
\begin{split}
\{M \in \cF_d(T) : \forall t_0 > 0\ &\exists t \ge t_0,\ g_{-t} M \in K\} \\
\subset
\{M \in \cF_d(T) :\ &\text{the horizontal flow on } M \text{ is uniquely ergodic}\}.
\end{split}
\]

Indeed, if for all $t_0 >0$ there exists $t \ge t_0$ such that $g_{-t}M\in K$, then
\[
\operatorname{proj}(g_{-t} M) \in \operatorname{proj}(K) \subset \cM_2.
\]
Since $\operatorname{proj}(K)$ is compact, the trajectory $\{\operatorname{proj}(g_{-t} M) : t > 0\}$ is non-divergent in $\cM_2$. By Masur's criterion, the horizontal straight-line flow on $M$ is uniquely ergodic.

By \Cref{claim:1_proof_ue_modularfibers},
\[
\mu_T(\{M \in \cF_d(T) : \text{the horizontal flow on } M \text{ is uniquely ergodic}\}) > 1 - \eps.
\]
Since $\eps > 0$ is arbitrary, (a) follows.

\begin{proof}[Proof of \Cref{claim:1_proof_ue_modularfibers}]
    The horizontal straight-line flow on $T \in \cH(0)$ is minimal, then there exists a compact set
\[
K_1 \subset \cH(0)
\]
 such that for all $t_0$ there exists $t \ge t_0$ for which
\[
  g_{-t}T \in K_1.
\]
Consider
\[
K_2 := p^{-1}(F^{-1}(K_1)) \subset \cH(1,1),
\]
where $F$ and $p$ are the maps in \cref{eq:forgetful_map,eq:big_fiber_covering} respectively.
The set $K_2$ is closed but not compact. Define
\[
C_\delta := \{ N \in K_2 : \text{distance between the singularities is bigger than } \delta \}.
\]
Then
$C_\delta \subset \cH(1,1)$
is compact for any $\delta>0$.
Since $K_1$ is compact, there exists a constant $\delta_1>0$ such that an Euclidean ball of radius $\delta_1$ can be immersed in every torus $T' \in K_1$.
Let $\delta>0$ satisfy
\[
\delta < \min\{\sqrt{\eps}\,\delta_1,\delta_1\}.
\]
The compact set 
\[
K:=C_\delta
\]
satisfies \cref{eq:measure_returning_points}.
Indeed,
\[
\mu_T(\{M \in \cF_d(T) : g_{-t} M \in K\})
\]
is the proportion of points in $T$ whose images under the affine map $g_{-t}$ lie outside the Euclidean ball of radius $\delta$ centered at the origin in $g_{-t} T$. Hence
\[
\frac{\area(T) - \pi \delta^2}{\area(T)}
> 1 - \eps.
\]
Since for all $t_0 \ge 0$ there exists $t \ge t_0$ such that $g_{-t} T \in K_1$, the claim follows.
\renewcommand{\qedsymbol}{$\triangle$}
\end{proof}

\end{proof}
\begin{cor}\label{cor:compact_continuity_set}
For every $\eps > 0$, there exists a compact set $K \subset \cF_d(T)$ with $\mu_T(K) > 1 - \eps$ and $\mu_T(\partial K) = 0$.
\end{cor}

\begin{proof}
Since the map
\[
\Pi_T : \cF_d(T) \to T \setminus \{0\}
\]
is a covering map of finite degree, the preimage $\Pi_T^{-1}(K')$ is compact whenever $K' \subset T \setminus \{0\}$ is compact.

Let $\nu_T$ be the normalized Haar measure on $T$. By definition,
\[
\mu_T(\Pi_T^{-1}(H)) = 0
\qquad \text{whenever }~ \nu_T(H) = 0,\ \ H \subset T \setminus \{0\}.
\]

Let $s$ be the injectivity radius of $T$, and let $\delta > 0$ be such that
\[
0 < \delta \le \min\{\sqrt{\eps}\, s, s\}.
\]

Define $K' := T \setminus B(0,\delta)$ and $K := \Pi_T^{-1}(K')$, where $B(0,\delta)$ is the Euclidean open ball in $T$ of radius $\delta$ centered at the origin. Then $K \subset \cF_d(T)$ is compact since $K'$ is compact.

Moreover, $\nu_T(\partial B(0,\delta)) = 0$ implies that $\mu_T(\partial K) = 0$. Since
\[
\nu_T(B(0,\delta)) = \frac{\pi \delta^2}{\area(T)},
\]
we have
\[
\mu_T(K) = 1 - \nu_T(B(0,\delta)) > 1 - \eps.
\]
This proves the claim.
\end{proof}

\subsection{Proofs of \texorpdfstring{\Cref*{prop:generic_points_for_rel_trem_m}}{} and \texorpdfstring{\Cref*{cor:equidistribution_balance_tremors}}{}}

\label{subsec:proof_of_generic_for_rel_trem_m}

\begin{proof}[Proof of \Cref{prop:generic_points_for_rel_trem_m}]\label{proof:prop:generic_points_for_rel_trem_m}
We follow the same ideas in the proof of \cite[Theorem~1.5(iii)]{ChaikaSmillieWeiss2026}.

The steps for the proof are as follows: we first state \Cref{claim:rel_equidistribution}, we indicate how this implies \Cref{prop:generic_points_for_rel_trem_m} and finally we prove \Cref{claim:rel_equidistribution}.

\begin{claimspec}{$\ddagger$} \label{claim:rel_equidistribution}
For every $\eps>0$ and every $\delta>0$, there exists $\ell_0>0$ such that for all $\ell\ge \ell_0$ there exists
$A\subset [0,\ell]$
with
$|A|>(1-\eps)\ell$
such that for all $t\in A$,
\[
\mathrm{dist}(\Rel_t\trem_\beta M,\Rel_t u_{s_0}M)<\delta.
\]
\end{claimspec}

We now finish the proof of the \Cref{prop:generic_points_for_rel_trem_m}.

Let $f\in C_c(\cH)$ be a continuous function with compact support.
We will show that for all $\eps'>0$, there exists $\ell_3>0$ such that for all $\ell\ge \ell_3$ we have
\begin{equation}
\label{ineq:equidist}
\left|
\int f\,\rmd\mu_{u_{s_0}T}
-
\frac{1}{\ell}\int_0^\ell f(\Rel_t\trem_\beta M)\,\rmd t
\right|
<\eps'.
\end{equation}

Towards this, note that $\supp(f)$ is compact, so let $\delta>0$ be such that if
\[
\mathrm{dist}(M_1,M_2)<\delta,
\]
then
\[
|f(M_1)-f(M_2)|<\eps'/3.
\]

Applying \Cref{claim:rel_equidistribution} with
\[
0<\eps<\frac{\eps'}{6\norm{f}_\infty}
\]
and $\delta$, let $\ell_0 >0$, such that for all $\ell  \ge \ell_0$, there is a set $A\subset [0,\ell]$ satisfying
\[
|A| > (1-\eps)\ell.
\]

For all $\ell\ge \ell_0$,
\[
I_\ell := \left|
\frac{1}{\ell}\int_0^\ell f(\Rel_t u_{s_0}M)\,\rmd t
-
\frac{1}{\ell}\int_0^\ell f(\Rel_t\trem_\beta M)\,\rmd t
\right|
\]
is bounded by
\[
\begin{split}
\frac{1}{\ell}\int_A |f(\Rel_t u_{s_0}M)- & f(\Rel_t\trem_\beta M)|\,\rmd t
+  
\frac{2\norm{f}_\infty \eps \ell}{\ell}.
\end{split}
\]
Hence, for all $\ell \ge \ell_0$
\[
I_\ell< 
\frac{|A|}{\ell}\frac{\eps'}{3}
+
2\norm{f}_\infty\eps
<
\frac{2\eps'}{3}.
\]

By part~(b) in \Cref{thm:rel_modular_fibers},  $u_{s_0}M$ is  generic for $\mu_{u_{s_0}T}$ since $u_{s_0}T$ has no horizontal closed geodesics. Hence, there exists $\ell_3 \ge \ell_0$ such that for all $\ell \ge \ell_3$,
\[
\left|
\int f\,\rmd\mu_{u_{s_0}T}
-
\frac{1}{\ell}\int_0^\ell f(\Rel_t u_{s_0}M)\,\rmd t
\right|
<
\frac{\eps'}{3}.
\]
By the triangle inequality, for all $\ell \ge \ell_3$, we obtain the inequality \eqref{ineq:equidist}.

Finally, we have:
\begin{proof}[Proof of \cref{claim:rel_equidistribution}]
Let $Q\subset \cH = \cH(1,1)$ be a compact set such that there is $\ell_1>0$ such that for $\ell\ge \ell_1$, the set
\[
A_1=A_1(\ell):=\{t\in[0,\ell]: \Rel_t u_{s_0}M\in Q\}
\]
satisfies
\[
|A_1|>(1-\eps/2)\ell.
\]
Such a $Q$ exists by \Cref{cor:compact_continuity_set}.

Let $\widetilde{Q}$ be the compact of marked translation surfaces that map to $Q$.

By \cite[Proposition~4.8]{ChaikaSmillieWeiss2026}, the map
\[
\{(\widetilde{q},\beta) : \widetilde{q} \in \cH_m,\ \beta \in \cT^+_q\} \longrightarrow \cH_m,
\qquad
(\widetilde q,\beta)\longmapsto \trem_\beta \widetilde q
\]
is continuous.

Fix some norm $\norm{\cdot}$ on $H^1(S,\Sigma;\R^2)$. For every $\delta>0$, there exists $\delta'>0$ such that for any
\[
\widetilde q\in \widetilde Q
\]
and $\beta_1,\beta_2\in \cT_{q}$ with
\[
L_{\widetilde q}(\beta_1)=L_{\widetilde q}(\beta_2)=s_0,
\]
if
\[
\norm{\beta_1-\beta_2}<\delta',
\]
then
\[
\mathrm{dist}(\trem_{\beta_1}\widetilde q,\trem_{\beta_2}\widetilde q)<\delta.
\]

Let $E\subset \cF_d(u_{s_0}T)$ be the collection of surfaces with uniquely ergodic horizontal flow. By \Cref{thm:unique_ergodicity_generic},
\[
\mu_{u_{s_0}T}(E)=1.
\]
From \cite[Corollary~4.2]{ChaikaSmillieWeiss2026}, the set
\[
\cC_{+,s_0}:=\{(M,\beta): M \in \cH,\ \beta\in C^+_M,\ L_M(\beta)=s_0\}
\]
is closed. That is, if $(M_n,\beta_n)\in \cC_{+,s_0}$
is a sequence such that
\[
M_n\longrightarrow M\in \cH,\qquad \beta_n \longrightarrow \beta\in H^1(S,\Sigma),
\]
then
$(M,\beta)\in \cC_{+,s_0}$.

Also by \cite[Corollary~4.3]{ChaikaSmillieWeiss2026}, if $M\in \cH$ has area $1$ and the horizontal flow is uniquely ergodic. For every convergent sequence $(M_n,\beta_n) \in \cC_{+,s_0}$ such that $M_n \to M$
we have
\[
\beta_n \longrightarrow s_0\formy{M}.
\]
The latter implies that for all $N\in E$ there exists $\alpha = \alpha(N)>0$ such that if
\[
N_1\in \cH,\qquad \mathrm{dist}(N_1,N)<\alpha
\]
and
\[
\beta_1\in C^+_{N_1},\qquad L_{N_1}(\beta_1)=s_0,
\]
then
\[
\norm{\beta_1-s_0\formy{N}}<\frac{\delta'}{2}.
\]

By making $\alpha$ smaller if necessary, we can assume that
\[
\norm{s_0\formy{N_1}-s_0\formy{N}}<\delta'/2.
\]

Denote by $V$ the open set
\[
V:=\{N_2\in\cH(1,1) : \exists N \in E,~ \mathrm{dist}(N_2,N)<\alpha(N)\}.
\]
Clearly $E\subset V$, hence $V$ is a set of $\mu_{u_{s_0}T}$ full measure.

Since $u_{s_0}M$ is a generic point for $\mu_{u_{s_0}T}$, there exists $\ell_2>0$ such that for all $\ell\ge \ell_2$, the set
\[
A_2=A_2(\ell):=\{t\in[0,\ell]: \Rel_t u_{s_0}M\in V\}
\]
satisfies
\[
|A_2|>(1-\eps/2)\ell.
\]

Let
\[
\ell_0=\max\{\ell_1,\ell_2\}.
\]
For $\ell\ge \ell_0$, let
\[
A:=A_1(\ell)\cap A_2(\ell).
\]
Then
\[
|A|>(1-\eps)\ell.
\]

Let $t\in A$ be arbitrary. For $\beta_t \in C^+_{\Rel_t M}$ such that
\[
\Rel_t\trem_\beta M=\trem_{\beta_t}\Rel_t M
\]
we have
\[
\norm{\beta_t-s_0\formy{\Rel_t M} }<\delta',
\]
hence for a marking $\widetilde{q}'_t$ of $\Rel_t\trem_\beta M$ and a marking $\widetilde{q}_t$ of $\Rel_t u_{s_0}M$,
\[
\mathrm{dist}(\widetilde{q}'_t,\widetilde{q}_t)<\delta.
\]
\renewcommand{\qedsymbol}{$\triangle$}
\end{proof}
\end{proof}

\begin{proof}[Proof of \Cref{cor:equidistribution_balance_tremors}]
\label{proof:cor:equidistribution_balance_tremors}
Through the proof we are assuming that $M$ has area 1. By Hahn decomposition, we can write
\[
\beta=\beta^+-\beta^-
\]
for $\beta^\pm \in C^+_M$.
We can assume
\[
\beta^+=\sum_{i=1}^{r^+} c_i \rho_i,\qquad \beta^-=\sum_{i=r^+ +1}^{r^+ + r^-} c_i \rho_i,
\]
where $r^+$ and $r^-$ are non-negative integers with
for $\rho_i\in C_M^{+,erg}$ such that $L_M(\rho_i) = 1$ and $  c_{i} \ge 0$ for all $i= 1,\dots, r^++r^-$. For simplicity, let $r $ be the sum $r^+ + r^-$. The foliation cocycles $\rho_1,\dots,\rho_r$ correspond to all the invariant ergodic probability measures for the horizontal flow on $M$, hence we can write
\[
\formy{M}=\sum_{i=1}^r \frac{1}{r} \rho_i.
\]

Define $s_1=r\max\{c_{r^+ + 1},\dots,c_r\}$, thus
\[
s_1\formy{M} + \beta = 
\sum_{i=1}^{r^+}\left(\frac{s_1}{r}+c_i\right)\rho_i
+ 
\sum_{i=r^++1}^r\left(\frac{s_1}{r}-c_i\right)\rho_i.
\]
For all $i = r^++1,\dots,r$ we have $\frac{s_1}{r}-c_i \geq 0$ then
\[
\beta' = s_1\formy{M} + \beta \in C_M^+.
\]
The affine map corresponding to $u_{-s_1}$ identifies the foliation cocycles on $C_M^+$ with $C_{u_{-s_1}M}^+$, so we can think of $\beta' \in C_{u_{-s_1}^+}$ and write 
\begin{equation}\label{eq:relation_after_horocycle}
\trem_\beta M = \trem_{\beta'}u_{-s_1}M.
\end{equation}
Let $M' = u_{-s_1}M \in \cF_d(T')$ with  $T' = u_{-s_1}T$ and $\beta' \in C^+_{M'}$ be as before. By linearity, $L_{M'}(\beta') = s_1$, thus by  \Cref{prop:generic_points_for_rel_trem_m} the $\Rel$ trajectory of $\trem_{\beta'} M'$ is generic for $\mu_{u_{s_1}T'} = \mu_{T}$. By \cref{eq:relation_after_horocycle}, the $\Rel$ trajectory of $\trem_\beta M$ is generic for $\mu_T$.

\end{proof}

\section{Orbit closures}\label{sec:orbit_closures}

Throughout this work, we assume that $T \in \cH(0)$ is a flat torus with no horizontal closed geodesics. This assumption will be stated explicitly when needed, but may be omitted in intermediate calculations. In particular, every surface in $\cE(T):=\cF_2(T)$ has aperiodic horizontal flow.

We classify surfaces in $\cE(T)$ according to the horizontal flow into three types: non-minimal (\emph{tor}), minimal non-uniquely ergodic (\emph{m-nue}) and minimal uniquely ergodic (\emph{min}), corresponding to $\cE^{(tor)}(T)$, $\cE^{(m-nue)}(T)$, and $\cE^{(min)}(T)$.

Explicitly,
\[
\cE^{(tor)}(T) = \{ T \#_I T : \hol{T}{I} = (x,0), \ |x| > 0 \},
\]
\[
\cE^{(m-nue)}(T)
=
\{ M \in \cE(T) : M \text{ has minimal non-uniquely ergodic horizontal flow} \}
\]
and
\[
\cE^{(min)}(T) = \cE(T) \setminus \left( \cE^{(tor)}(T) \cup \cE^{(m-nue)}(T) \right).
\]

Let $a \ge 0$ and define
\[
\SU_{\le a}(T) := 
\left\{ 
\trem_{\beta'} M' : M' \in \cE(T),\ \beta' \in \balT{M'},\ |L|_{M'}(\beta') \le a 
\right\}.
\]

Similar sets were introduced in \cite{ChaikaSmillieWeiss2026} under the name of ``spiky fish'' to describe orbit closures of the horocycle flow. We use the notation $\SU$ for \emph{sea urchin}, as these sets are more restricted than the spiky fish and the tremored surfaces in $\SU_{\le a}(T) \setminus \cE(T)$ resemble the spikes of a sea urchin.

We devote this section to proving the following result (see \cpageref{proof:main_orbit_result}).

\begin{prop}\label{prop:main_orbit_result}
Assume that $\cE^{(m-nue)}(T) \neq \emptyset$. Let $M \in \cE(T)$ be a translation surface whose horizontal flow is not ergodic with respect to $\Leb$ and has no horizontal closed geodesics. Let $\beta \in \balT{M}$ be a balanced foliation cocycle with total variation $|L|_M(\beta) = a \ge 0$. If $\Rel_t M$ is defined for all $t \ge 0$, then
\begin{equation*} 
\overline{
\left\{
\Rel_{t} \trem_{\beta} M : t \ge 0 
\right\}
}
=
\SU_{\le a}(T).
\end{equation*}
\end{prop}

Dropping the requirement of balanced tremors, \Cref{prop:main_orbit_result} shows that, whenever $\cE(T)$ contains surfaces whose horizontal flow is minimal but not uniquely ergodic, real Rel trajectories of a tremored surface are dense among tremored surfaces in the fiber $\cE(T)$ with no greater variation.

Note that when $\beta = 0$, we recover the density statement in item~(2) of \Cref{thm:real_rel_classifi} since $\SU_{\le 0}(T) = \cE(T)$.

As a consequence of \Cref{prop:main_orbit_result}, we obtain the following.

\begin{cor}\label{cor:proof:thm:1}
Assume that $\cE^{(m-nue)}(T) \neq \emptyset$. Let $M \in \cE(T)$ and $\beta' \in \mathcal{T}_M$. Then
\[
\overline{
\left\{
\Rel_{t} \trem_{\beta'} M : t \ge 0 
\right\}
}
=
\SU_{\le a'}(u_{s_0}T),
\]
where $s_0 = L_M(\beta')$ and $a' = |L|_M(\beta' - s_0\,\formy{M})$.
\end{cor}

\subsection{Proofs of \texorpdfstring{\Cref*{thm:1:problem:1}}{} and \texorpdfstring{\Cref*{cor:proof:thm:1}}{}}\label{sec:proof:thm:1:problem:1}

\begin{proof}[Proof of \Cref{thm:1:problem:1}]

Let $M \in \cE^{(m\text{-}nue)}(T)$ and $\beta \in \cT_M$. By \Cref{cor:proof:thm:1}, we obtain $T' = u_{s_0}T$ and 
\[
a' = |L|_M(\beta - s_0\,\formy{M}) \ge 0
\]
such that
\[
\overline{
\left\{
\Rel_t \trem_\beta M : t \ge 0
\right\}
}
=
\SU_{\le a'}(T').
\]

Since both $\Rel_t M$ and $\Rel_t \trem_\beta M$ are defined for all $t \in \R$, we have
\[
\left\{
\Rel_t \trem_\beta M : t \in \R
\right\}
\subset \SU_{\le a'}(T').
\]
The equality after taking the closure on the left follows from the fact that $\SU_{\le a'}(T')$ is closed and
\[
\left\{
\Rel_t \trem_\beta M : t \ge 0
\right\}
\subset
\left\{
\Rel_t \trem_\beta M : t \in \R
\right\}.
\]

Moreover, if $a' \neq 0$, the holonomy of the closed geodesics on $\trem_\beta M$ differs from that on $M$. This implies that
\[
\SU_{=0}(T') = \cE(T') \subsetneq \SU_{\le a'}(T').
\]
$\SU_{\le a'}(T')$ is not $\SL(2,\R)$-invariant. For instance,
\[
g_h \trem_\beta M = \trem_{e^h\beta}(g_hM),
\]
and in general $g_hM \notin \cE(T')$. Moreover,
\[
|L|_{g_hM}(e^h\beta) = e^h |L|_{M}(\beta).
\]
Thus, for all sufficiently large $h > 0$, we have $|L|_{g_hM}(e^h\beta) > a'$. Hence the $\SL(2,\R)$-orbit of $\trem_\beta M$ is not contained in $\SU_{\le a'}(T')$.

\end{proof}

\begin{proof}[Proof of \Cref{cor:proof:thm:1}]
 By \Cref{lem:balT_decomposition}, $\beta = \beta' - c \formy{M} \in \balT{M}$. \Cref{prop:main_orbit_result} implies that 
 \begin{equation*} 
\overline{
\left\{
\Rel_{t} \trem_{\beta} M : t \ge 0 
\right\}
}
=
\SU_{\le a'}(T).
\end{equation*}
For every $s \in \R$, the map $u_s$ induces an identification $\mathcal{T}_M \simeq \mathcal{T}_{u_sM}$, see \cite[\S~6]{ChaikaSmillieWeiss2026}. 
The map $u_s$ is a homeomorphism that commutes with $\Rel$ and $\trem$, that is $\Rel_t u_s M = u_s \Rel_t M$ and $\trem_{\beta} u_sM = u_s \trem_\beta M$.

Moreover, the foliation cocycle $s \formy{M}$ satisfies  
\[
\trem_{s\formy{M}} M = u_{s}M
\]
and $L_{u_sM}(\beta) = L_{M}(\beta)$.
This implies
\begin{equation}\label{eq:rel_trem_shift}
u_{s_0}\left(\overline{
\left\{
\Rel_{t} \trem_{\beta} M : t \ge 0 
\right\}
}\right)
=
\overline{
\left\{
\Rel_{t} \trem_{\beta'} M : t \ge 0 
\right\}
}
\end{equation}
and
\begin{equation}\label{eq:u_shift_SU}
u_{s_0}\,\SU_{\le b}(T) = \SU_{\le b}(u_{s_0} T), \qquad b \ge 0.
\end{equation}
By combining \cref{eq:rel_trem_shift} and \cref{eq:u_shift_SU}, we obtain the result.
\end{proof}

\subsection{Proof of \texorpdfstring{\Cref*{prop:main_orbit_result}}{}}
The proof of \Cref{prop:main_orbit_result} requires two intermediate results: \Cref{lem:approx_at_same_variation} and \Cref{lem:pick_up_fiber_with_rel}, which we first state.

\begin{prop}\label{lem:approx_at_same_variation}
Assume $\cE^{(m-nue)}(T) \neq \emptyset$. Let $M' \in \cE^{(m-nue)}(T)\cup \cE^{(tor)}(T)$ and $\beta' \in \balT{M'}$ with $|L|_{M'}(\beta')=a$. Then for every $M \in \cE^{(m-nue)}(T)\cup \cE^{(tor)}(T)$, there exist a sequence $s_j \to \infty$ such that for every $\beta \in \balT{M}$ with $|L|_M(\beta)=a$ we have
\[
\Rel_{s_j}\trem_\beta M \longrightarrow \trem_{\beta'} M'.
\] 
\end{prop}

The proof of \Cref{lem:approx_at_same_variation} (\cpageref{proof:approx_at_same_variation})  is the focus of \Cref{sec:renormalization_approximations}.

\begin{prop}\label{lem:pick_up_fiber_with_rel}
Let $T \in \cH(0)$ be a torus such that $\cE^{(m-nue)}(T) \neq \emptyset$.
Let $M \in \cE^{(tor)}(T) \cup \cE^{(m-nue)}(T)$ and $\beta \in \balT{M}$.
If $M \in \cE^{(tor)}(T)$, assume that its real Rel trajectory is defined
for all positive times. Then
\[
\overline{\{ \Rel_t \trem_\beta M : t \ge 0 \}}
\supset
\{\trem_{h\beta} M : h \in [0,1]\}.
\]
\end{prop}

We will deduce \Cref{lem:pick_up_fiber_with_rel} (\cpageref{proof:pick_up_fiber_with_rel}) using \Cref{lem:rel_times_specific_exchange}.  \Cref{sec:lemmas_pick_up_fiber_with_rel} treats these statements.

\begin{rmk}
The assumption $\cE^{(m-nue)}(T) \neq \emptyset$ is necessary. 
Assume that $T$ is normalized as in \Cref{lem:change_coordinates} with $\alpha \in (0,1)$ irrational. 
By \Cref{thm:nue_skew_prod}, $\alpha$ has bounded partial quotients if and only if $\cE^{(m-nue)}(T) = \emptyset$.

By \cite[Theorem~1.1]{Carlos2025}, $\alpha$ has bounded partial quotients if and only if the real Rel trajectories are not recurrent. More precisely, for every $M \in \cE^{(tor)}(T)$ and $\beta \in C^{+}_M \setminus \{0\}$, there exist an open set $U$ containing $\trem_\beta M$ and $\widetilde{t} > 0$ such that
\[
\Rel_t \trem_\beta M \notin U \quad \text{for all } t \ge \widetilde{t}.
\]
This implies that there exists some $1>h'>0$ such that
\[
\overline{\left\{\Rel_t\trem_\beta M : t \ge \widetilde{t}~ \right\}} \cap \left\{ \trem_{h\beta} M : h \in (h',1) \right\} = \emptyset.
\]
\end{rmk}

\begin{proof}[Proof of \Cref{prop:main_orbit_result}]\label{proof:main_orbit_result}
Let $M \in \cE(T)$ and $\beta \in \balT{M}$ be fixed as in the the hypothesis. Denote the trajectory of $\trem_\beta M$ by
\[
\mathcal{O}(\trem_\beta M) := \{\Rel_t \trem_\beta M : t \ge 0\}.
\]

By \Cref{lem:approx_at_same_variation}, we obtain
\[
\overline{\mathcal{O}(\trem_\beta M)} \supset \SU_{=a}(T),
\]
where
\[
\SU_{=a}(T) :=
\left\{
\trem_{\beta'} M' : M' \in \cE(T),\ \beta' \in \balT{M'},\ |L|_{M'}(\beta') = a
\right\}.
\]

By \Cref{lem:pick_up_fiber_with_rel}, we also have
\begin{equation}\label{eq:two_step_pick_up}
\overline{\mathcal{O}(\trem_\beta M)}
\supset
\{\trem_{h\beta} M : h \in [0,1]\}.
\end{equation}

The real Rel flow is continuous whenever it is defined: if $N_i \to N$ and $\Rel_s N$ is defined, then for all sufficiently large $i$, $\Rel_s N_i$ is defined and
\[
\Rel_s N_i \to \Rel_s N \quad \text{as } i \to \infty.
\]
It implies that if $N \in \overline{\mathcal{O}(\trem_\beta M)}$, then $\Rel_s N \in \overline{\mathcal{O}(\trem_\beta M)}$ whenever defined. Particularly, for all $h \ge 0$ and for all $t \ge 0$, $\Rel_t\trem_{h\beta}M$ is defined. 

Since $|L|_M(h\beta) = h a$, combining \cref{eq:two_step_pick_up} with \Cref{lem:approx_at_same_variation} (replacing $\beta$ with $h\beta$ and $a$ by $a'=ha$), we obtain
\begin{equation}\label{eq:part_one_final}
\overline{\mathcal{O}(\trem_\beta M)} \supset \bigcup_{a' \in [0,a]} \SU_{=a'}(T) = \SU_{\le a}(T).
\end{equation}

On the other hand, it is immediate that
\begin{equation}\label{eq:part_two_final}
\mathcal{O}(\trem_\beta M) \subset \SU_{\le a}(T).
\end{equation}

Since $\SU_{\le a}(T)$ is closed, combining \Cref{eq:part_one_final} and \Cref{eq:part_two_final} yields the result.
\end{proof}

\subsection{Area exchange to control tremors}\label{sec:area_exchange_mechanism}

We study how the real Rel trajectory of a tremored surface changes its period coordinates for surfaces in $\cE$. These changes can be computed explicitly.

We first recall the following result.

\begin{prop}[{\cite[Proposition 3.2 and Lemma 10.5]{ChaikaSmillieWeiss2026}}]

\label{prop:slit_represent}
    Let $T \in \cH(0,0)$ be a torus with two marked points. Let $I_1$ and $I_2$ be two saddle connections in $T$. Then 
    \[
    T \#_{I_1} T =T \#_{I_2} T \in \cE(T)
    \]
    if and only if the  corresponding homology classes $[I_1]$ and $[I_2]$ are equal as elements of
    \[
    H_1\left( T, \Sigma; \Z /2\Z \right).
    \]
The saddle connections $I_1$ and $I_2$ partition $T$ into the components of $T \setminus (I_1 \cup I_2)$, which admit a two-coloring. No two adjacent components share the same color.
\end{prop}
    Let $A_1$ and $A_2$ be the two-colored regions in \Cref{prop:slit_represent}. We define the \emph{area exchange} associated to the segments $I_1$ and $I_2$ as
\[
\frac{|\area(A_1)-\area(A_2)|}{\area(T)}
=
\frac{|\area(T)-2\area(A_1)|}{\area(T)},
\]
since $\area(A_1)+\area(A_2)=\area(T)$.

Let $M \in \cE(T)$ and suppose that $T^1 \#_I T^2$ is a marked representation. In period coordinates we write
\begin{equation*}\label{eq:typical_coordinates_et}
\bigl(\hol{T}{\zeta_1^{1}}, \hol{T}{\zeta_2^{1}}, \hol{T}{\zeta_1^{2}}, \hol{T}{\zeta_2^{2}}, \hol{T}{I} \bigr) \in (\R^2)^5,
\end{equation*}
where $\zeta_1^{i}, \zeta_2^{i}$ generate $H_1(T^i)$ seen as elements of $H_1(M,\Sigma)$ and $I \subset T$ is a geodesic segment. Then 
\[\{\zeta_1^{i}:i=1,2\} \cup \{\zeta_2^{i}:i=1,2\} \cup \{I\}\]generate $H_1(M,\Sigma)$.

Assume that $M_t = \Rel_t M$ is defined for some $t \in \R$. Then $M_t$ admits two representations
\begin{equation}
\label{eq:1_form_polygonal}
M_t = T \#_{I_t} T
\end{equation}
and
\begin{equation}
\label{eq:2_form_polygonal}
M_t = T \#_{I'_t} T.
\end{equation}

In a marking corresponding to \eqref{eq:1_form_polygonal}, the period coordinates are

\begin{equation}
\label{eq:1_rel_form_polygonal}
\bigl(\hol{T}{\zeta_1^{1}}, \hol{T}{\zeta_2^{1}}, \hol{T}{\zeta_1^{2}}, \hol{T}{\zeta_2^{2}}, \hol{T}{I} + (t,0) \bigr),
\end{equation}
since real Rel acts by adding $(t,0)$ to the slit coordinate.

In a marking corresponding to \eqref{eq:2_form_polygonal}, the period coordinates are

\begin{equation}
\label{eq:2_rel_form_polygonal}
\bigl(\hol{T}{\zeta_1^{1}}, \hol{T}{\zeta_2^{1}}, \hol{T}{\zeta_1^{2}}, \hol{T}{\zeta_2^{2}}, \hol{T}{I'_t} \bigr),
\end{equation}

with
\[
\hol{T}{I} + (t,0) - \hol{T}{I'_t} \in 2\Lambda,
\]
where $\Lambda$ is the lattice defining $T$.

The study of the period coordinates of $\Rel_t \trem_\beta M$ is more subtle. Intuitively, as $t \to \infty$, the segment $I_t$ becomes longer and its direction tends to the horizontal. Since the horizontal flow on $T$ is minimal, the values of $\hol{\Rel_t \trem_{\beta} M}{\zeta_k^i}$ become asymptotically proportional to $\hol{\trem_{\beta} M}{\zeta_k^i}$, with proportionality by the area exchange associated with $I_t$ and $I'_t$.

\subsection{Proof of \texorpdfstring{\Cref*{lem:approx_at_same_variation}}{}}\label{sec:renormalization_approximations}
We prove an approximation result along real Rel trajectories with control on the associated foliation cocycles.

\begin{lem}\label{lem:approx_by_nue}
Let $T \in \cH(0)$ be as above and assume $\cE^{(m-nue)}(T) \neq \emptyset$. 
 For every $M, M' \in \cE^{(m-nue)}(T)\cup \cE^{(tor)}(T)$ there exist $s_j \to \infty$ such that for every $\beta' \in C^{+}_{M'}$ with $L_{M'}(\beta')=1$, there exists $\widetilde{\beta} \in C^{+}_M$ with $L_M(\widetilde{\beta})=1$ satisfying
\[
\Rel_{s_j} M \longrightarrow M', \qquad \norm{\widetilde{\beta}_j - \beta'} \longrightarrow 0,
\]
where $\widetilde{\beta}_j$ is defined by
\[
\trem_{\widetilde{\beta}_j} \Rel_{s_j}M = \Rel_{s_j} \trem_{\widetilde{\beta}} M.
\]
Hence $\Rel_{s_j}\trem_{\widetilde{\beta}} M \to \trem_{\beta'} M'$.
\end{lem}

We begin by deducing \Cref{lem:approx_at_same_variation}. The proof of \Cref{lem:approx_by_nue} is deferred to \cpageref{proof:approx_by_nue}.

\begin{proof}[Proof of \Cref{lem:approx_at_same_variation}] \label{proof:approx_at_same_variation}
Recall that in the hypothesis, $\beta'$ is a balanced foliation cocycle.
By \Cref{lem:balT_decomposition}, we can write
\[\beta' = {\beta'}^{+} - {\beta'}^{-}\]
with ${\beta'}^{+}, {\beta'}^{-} \in C^{+,erg}_{M'}$. Then $L_{M'}({\beta'}^{+}) = L_{M'}({\beta'}^{-}) = a/2$. Let $s_j$ be given by \Cref{lem:approx_by_nue}. Then there exist distinct ${\beta}^{+}, {\beta}^{-} \in C^{+,erg}_{M}$ such that $\beta = {\beta}^{+} - {\beta}^{-} \in \balT{M}$ and $|L|_M(\beta)=a$, with
\[
\Rel_{s_j} M \to M', \qquad \norm{\beta - \beta'} \to 0.
\]
Hence $\Rel_{s_j} \trem_{\beta} M \to \trem_{\beta'} M'$.

The involution $\iota : M \to M$ is a translation equivalence and induces a continuous map on $\balT{M}$. 
Additionally, 
\[
\{\beta'' \in \balT{M} : |L|_M(\beta'') = a\} = \{\beta,\iota^*\beta\}.
\]
If $\beta \in \balT{M}$ and $s_j \to \infty$ are such that
\[
\Rel_{s_j} \trem_{\beta} M \to \trem_{\beta'} M',
\]
then
\[
\Rel_{s_j} \trem_{\iota^*\beta} M \to \trem_{\iota^*\beta'} M'.
\]
Finally, as translation surfaces, $\trem_{\beta'} M'$ and $\trem_{\iota^*\beta'} M'$ coincide.
\end{proof}

\begin{proof}[Proof of \Cref{lem:approx_by_nue}] \label{proof:approx_by_nue}
Without loss of generality, we may assume that $T \in \cH(0)$ has area one and is normalized as in \Cref{sec:geom_interpretation} and \Cref{lem:change_coordinates}, with $\alpha$ irrational. Then $M$ and $M'$ have area two. We may assume $\beta' \in C^{+,erg}_{M'}$ and we will find $\widetilde{\beta} \in C^{+,erg}_M$ as required.

Since $\alpha$ has unbounded partial quotients (by \Cref{thm:nue_skew_prod} and \Cref{rmk:nue}), let $q_{i_j}$ be a subsequence of denominators of best approximants such that $a_{i_j+1} \to \infty$. By \Cref{lem:renormal_on_fiber} we may take $t_j = \log q_{i_j}$.

Denote $T_j = g_{-t_j}T$. Let $\eps>0$ be small and define markings 
\[
\begin{split}
T^1_j \#_{F_j} T^2_j &\quad \text{of } g_{-t_j}M \text{ with } \hol{T_j}{F_j} = \left(\frac{u_j}{q_{i_j}},v_jq_{i_j} \right),\\
T^1_j \#_{G_j} T^2_j &\quad \text{of } g_{-t_j}M' \text{ with } \hol{T_j}{G_j} = \left(\frac{x_j}{q_{i_j}},y_j q_{i_j}\right),
\end{split}
\]
where
\[
|x_j|/q_{i_j} + |y_j|q_{i_j} < \eps \quad \text{ and }\quad |u_j|/q_{i_j} + |v_j|q_{i_j} < \eps
\]
for all $j$ such that $t_j \ge \widetilde{t}$ as in \Cref{lem:renormal_on_fiber} and \Cref{thm:divergence_nue}. Let $\widetilde{j}>0$ such that $t_j \ge \widetilde{t}$ for all $j \ge \widetilde{j}$. If $M' \in \cE^{(tor)}(T)$, assume $x_j = x \neq 0$ and $y_j = 0$ for all $j$. Likewise, if $M \in \cE^{(tor)}(T)$, assume $u_j = u > 0$ and $v_j = 0$ for all $j$.

For $j$ sufficiently large, define
\[
s_j = 2q_{i_j} - u_j + x_j.
\]
Then $s_j \to \infty$ as $j \to \infty$. Indeed, for every $\eps \in (0,1/2)$ and increasing $\widetilde{j}$ if necessary,
\[
0<2(1 - \eps) q_{i_j}  < s_j < 2(1 + \eps) q_{i_j} 
\quad \text{for all }~ j \ge \widetilde{j}.
\]
Observe that a marking for $\Rel_{s_j/q_{i_j}}\, g_{-t_j} M$ is of the form
\[
T^1_j \#_{J_j} T^2_j
= T^1_j \#_{J'_j} T^2_j,
\]
where
\[
\hol{T_j}{J_j} = \left(2 + \frac{x_j}{q_{i_j}},v_jq_{i_j}\right),
\qquad
\hol{T_j}{J'_j} = \left(\frac{x_j}{q_{i_j}},v_jq_{i_j}+(-1)^{i_j+1} 2 q_{i_j} \norm{q_{i_j}\alpha}\right).
\]
By \cref{eq:coor_norma} and \Cref{prop:slit_represent},
\[
\hol{T_j}{J_j} - \hol{T_j}{J'_j} \in 2\Lambda_{i_j},
\]
which determines the holonomy of $J'_j$.

The segments $J_j$ and $J'_j$ intersect once at their midpoints, forming a parallelogram. The area of this parallelogram is
\[
b_j = \frac{\left(2 + \frac{x_j}{q_{i_j}}\right) q_{i_j} \norm{q_{i_j}\alpha}}{2}.
\]
Since $\frac{x_j}{q_{i_j}} \to 0$, $|x_j|\norm{q_{i_j}\alpha} < \frac{|x_j|}{q_{i_j+1}}$ and $q_{i_j}\norm{q_{i_j}\alpha} < \frac{1}{a_{i_j+1}}$, we obtain $b_j \to 0$ as $j \to \infty$.

A marking of $\Rel_{s_j} M$ is given by
\[
T^1 \#_{H_j} T^2 = T^1 \#_{H'_j} T^2,
\]
where
\[
\hol{T}{H_j} = (2 q_{i_j} + x_j, v_j), \qquad
\hol{T}{H'_j} = \left(x_j, v_j +(-1)^{i_j+1} 2 \norm{q_{i_j}\alpha}\right),
\]
via the affine map induced by $g_{t_j}$. Since this map preserves area, the parallelogram formed by $H_j$ and $H'_j$ is $b_j$.

The markings of $M'$ and $\Rel_{s_j} M$, denoted by $T^1 \#_{I_j} T^2$ and $T^1 \#_{H'_j} T^2$, have comparable period coordinates. They share the same coordinates from $T$, and the slit holonomies have identical $x$-coordinates:
\begin{equation}\label{eq:slit_coord_rel_approxis}
\hol{T}{I_j} = (x_j,y_j), \qquad
\hol{T}{H'_j} = \left(x_j, v_j + (-1)^{i_j+1} 2 \norm{q_{i_j}\alpha}\right).
\end{equation}
The $y$-coordinates differ by a quantity tending to zero, hence $\Rel_{s_j} M \to M'$, as $j \to \infty$.

For $M'$, let $\mu'_j = \Leb|_{A'_{j}}$ be the probability measure for the flow in the direction of $I_j$ obtained by restricting $\Leb$ to a connected component $A'_{j} \subset M' \setminus (I_j \cup \iota(I_j))$. 

Let $\nu'_j$ be the corresponding transverse measure  and $\beta'_j$ the associated foliation cocycle. By \Cref{thm:divergence_nue}, after increasing $\widetilde{j}$ and replacing $A'_{j}$ by $\iota(A'_{j})$ if necessary, we have
\[
\norm{\beta' - \beta'_j} < \eps/4 \quad \text{for all }~ j \ge \widetilde{j}.
\]
If $M' \in \cE^{(tor)}(T)$, then $\beta'_j = \beta'$ for all $j$, since $I_j = I$.

For $\Rel_{s_j}M$,  let  $\widehat{C}_j \subset \Rel_{s_j} M \setminus ( H'_j \cup \iota(H'_j))$ be a connected component and set $\hat{\mu}_j = \Leb|_{\widehat{C}_j}$, an invariant probability measure for the flow on $\Rel_{s_j}M$ in the direction of $H'_j$. Let $\widehat{\nu}_j$ be the corresponding transverse measure. 
The period coordinates given by the markings on $M'$ and $\Rel_{s_j}M$ differ only by the vectors in \cref{eq:slit_coord_rel_approxis}.
Since $\mu'_j$ and $\widehat{\mu}_j$ are both restrictions of $\Leb$ in charts,
by increasing $\widetilde{j}$ and replacing $\widehat{C}_j$ by $\iota(\widehat{C}_j)$ if necessary, we obtain that 
\[
\norm{\beta'_j - \beta_{\widehat{\nu}_j}} < \eps/4
\quad \text{for all }~ j \ge \widetilde{j}.
\]

The area contained by the parallelogram between $H_j$ and $H'_j$ can be made arbitrarily close to $0$ by increasing $\widetilde{j}$. Thus, let  $B_j \subset \Rel_{s_j} M \setminus (H_j \cup \iota(H_j))$ be a connected component such that $\Leb(B_j \cap \widehat{C}_j) = 1-b_j$. Set $\mu_j = \Leb|_{B_j}$ and $\nu_j$ the corresponding transverse measure. 
By making $\widetilde{j}$ larger, we can assume that 
\[
\norm{\beta_{\nu_j} - \beta_{\widehat{\nu}_j}} < \eps/4 \quad \text{for all }~ j \ge \widetilde{j}.
\]
Since 
\[
\holy{\Rel_{s_j}M}{H_j},\ \holy{\Rel_{s_j}M}{H'_j} \longrightarrow 0,
\]
the cocycles $\beta_{\nu_j}$ and $\beta_{\widehat{\nu}_j}$ are close to foliation cocycle $\widetilde{\beta}_j \in C^{+,erg}_{\Rel_{s_j}M}$ for the horizontal flow on $\Rel_{s_j}M$, that is
\[
\norm{\beta_{\nu_j} - \widetilde{\beta}_j} < \eps/4 \quad \text{for all }~ j \ge \widetilde{j}
\]
with
\[
L_{\Rel_{s_j}M}(\widetilde{\beta}_j)=1.
\]
Moreover, $\widetilde{\beta}_j$ corresponds to a foliation cocycle on $M$, which we denote by $\widetilde{\beta}_j$ as well, via the natural identification 
\[
C_{M}^{+,erg} \simeq C_{\Rel_{s_j}M}^{+,erg}.
\]
That is,
\[
\trem_{\widetilde{\beta}_j} \Rel_{s_j}M = \Rel_{s_j} \trem_{\widetilde{\beta}_j} M.
\]

Since $L_{M}(\widetilde{\beta}_j) = L_{\Rel_{s_j}M}(\widetilde{\beta}_j) = 1$ and $C_{M}^{+,erg}$ is spanned by two foliation cocycles, after passing to a subsequence we may assume that $\widetilde{\beta}_j$ is constant. Denote this common value by $\widetilde{\beta}$.

Finally, by the triangle inequality,
\[
\norm{\beta' - \widetilde{\beta}_j} < \eps \quad \text{for all } j \ge \widetilde{j}.
\]
By continuity of the tremor map, for all sufficiently large $j$, a marking of 
\[\Rel_{s_j}\trem_{\beta} M\] 
is arbitrarily close to a marking of $\trem_{\beta'} M'$, and the proof is complete.
\end{proof}

\subsection{Proof of \texorpdfstring{\Cref*{lem:pick_up_fiber_with_rel}}{}} \label{sec:lemmas_pick_up_fiber_with_rel}

We defer the proof of \Cref{lem:pick_up_fiber_with_rel} to \cpageref{proof:pick_up_fiber_with_rel}, since it depends on the following result.

\begin{lem}\label{lem:rel_times_specific_exchange}
Let $T \in \cH(0)$ be a torus with $\cE^{(m-nue)}(T) \neq \emptyset$. Let $M \in \cE^{(tor)}(T) \cup \cE^{(m-nue)}(T)$. If $M \in \cE^{(tor)}(T)$, assume its real Rel trajectory is defined for all positive times.

For every $h \in [0,1]$, there exists a sequence $s_j \to \infty$ as $j \to \infty$ satisfying
\begin{enumerate}
    \item $\Rel_{s_j} M \longrightarrow M.$

\item For each $j$ we can represent $\Rel_{s_j} M$ in two ways,
\[
T \#_{F_j} T = T \#_{F'_j} T,
\]
such that the corresponding area exchange $h_j$ satisfies $h_j \to h$.

\item For each $j$ the direction of the segments $F_j,~F'_j \subset T$ converges to the horizontal direction and as $j \to \infty$
\[
\begin{split}
    \holx{T}{F_j},~\holx{T}{F'_j} \to \infty,\\
    \holy{T}{F_j},~\holy{T}{F'_j} \to 0.
\end{split}
\]
\item We can write $M = T \#_{I_j} T$ with $\holx{T}{I_j} = \holx{T}{F'_j}$ and 
\[
\lim_{j \to \infty}|\holy{T}{I_j} - \holy{T}{F'_j}| = 0.
\]
Where the sequence $\{I_j\}$ is as in \Cref{lem:renormal_on_fiber} and \Cref{thm:divergence_nue}.
\end{enumerate}

\end{lem}

\begin{proof}
Without loss of generality, we assume that $T \in \cH(0)$ has area one and is normalized as in \Cref{sec:geom_interpretation} and \Cref{lem:change_coordinates}, where $\alpha \in (0,1)$ is irrational.

Write $\alpha = [a_1,a_2,\dots]$ with unbounded partial quotients by \Cref{thm:nue_skew_prod} and \Cref{rmk:nue}.

Choose a subsequence $\{i_j\}$ with $a_{i_j+1} \to \infty$, let $p_{i_j}/q_{i_j}$ be the corresponding convergents of $\alpha$, and set $t_j = \log q_{i_j}$. 

From \cref{eq:coor_norma}, $T_j = g_{-t_j}T$ is defined by the lattice
\[
\Lambda_{i_j} = \myspan\left\{
\left(1, (-1)^{i_j} q_{i_j}\norm{q_{i_j}\alpha}\right),
\left(\frac{q_{i_j-1}}{q_{i_j}}, (-1)^{i_j-1} q_{i_j}\norm{q_{i_j-1}\alpha}\right)
\right\}.
\]

Applying \Cref{lem:renormal_on_fiber} along $\{t_j\}$ we obtain segments $I_j \subset T$ such that
\begin{equation}\label{eq:rep_1_on_fiber}
M = T \#_{I_j} T, \quad \hol{T}{I_j} = (x_j, y_j),
\end{equation}
and
\[
 \frac{|x_j|}{q_{i_j}} + |y_j| q_{i_j} \to 0.
\]

For each $j$, represent $M_j = g_{-t_j}M$ via the affine map associated with $g_{-t_j}$ as
\[
M_j = T_j \#_{I'_j} T_j,
\]
with
\[
\hol{T_j}{I'_j} = \left(\frac{x_j}{q_{i_j}},\, y_j q_{i_j}\right).
\]

For $0 \le m \le \left\lfloor \frac{a_{i_j+1}}{2} \right\rfloor$, let $J_j^m \subset T_j$ satisfy
\[
\hol{T_j}{J_j^m} = \left(\frac{x_j}{q_{i_j}} + 2m,\, y_j q_{i_j}\right).
\]
Then
\begin{equation}\label{eq:eq:change_slits_with_m}
\Rel_{2m} M_j = T_j \#_{J_j^m} T_j = T_j \#_{{J'}_j^m} T_j,
\end{equation}
with
\[
\hol{T_j}{{J'}_j^m} = \left(\frac{x_j}{q_{i_j}},\, y_j q_{i_j} + (-1)^{i_j+1} 2m q_{i_j}\norm{q_{i_j}\alpha}\right).
\]
The first equality in \cref{eq:eq:change_slits_with_m} follows by definition of the real Rel flow. The last equality follows from the first part of \Cref{prop:slit_represent} and the fact that 
\[
\hol{T_j}{J_j^m} - \hol{T_j}{{J'}_j^m} \in 2\Lambda_{i_j}.
\]

The segments $J_j^m$ and ${J'}_j^m$ share endpoints and intersect $2m-1$ times in their interiors at equally spaced points. By \Cref{prop:slit_represent},
\[
T_j \setminus \bigl(J_j^m \cup {J'}_j^m\bigr)
\]
decomposes into $2m$ polygons, which can be two-colored so that adjacent polygons have different colors. Denote by $A_1$ and $A_2$ the unions of polygons of each color.

Among these, $2m-1$ are parallelograms with sides
\[
\left(\frac{\frac{x_j}{q_{i_j}} + 2m}{2m},\, \frac{y_j q_{i_j}}{2m}\right),
\quad
\left(\frac{\frac{x_j}{q_{i_j}}}{2m},\, \frac{y_j q_{i_j} + (-1)^{i_j+1} 2m q_{i_j}\norm{q_{i_j}\alpha}}{2m}\right).
\]
Label them $p_1,\dots,p_{2m-1}$ starting from the marked point of $T_j$ in the direction of $J_j^m$.

The remaining polygon $p_{2m}$ has two vertices at the endpoints of $J_j^m$ (and ${J'}_j^m$) and shares edges with $p_1$ and $p_{2m-1}$.

Without loss of generality, assume that the parallelograms
\[
p_1, p_3, \dots, p_{2m-1}
\]
form $A_1$, and the remaining polygons
\[
p_2, p_4, \dots, p_{2m}
\]
form $A_2$.

For $k = 1,\dots,2m-1$, we compute
\[
\area(p_k)
=
\left|
\det
\begin{pmatrix}
\frac{x_j}{2m q_{i_j}} + 1 & \frac{y_j q_{i_j}}{2m} \\
\frac{x_j}{2m q_{i_j}} & \frac{y_j q_{i_j}}{2m} + (-1)^{i_j+1} q_{i_j}\norm{q_{i_j}\alpha}
\end{pmatrix}
\right|.
\]
A direct computation yields
\[
\area(p_k)
=
\left|
\frac{y_j q_{i_j}}{2m}
+
(-1)^{i_j+1}
\left(
\frac{x_j}{2m} + q_{i_j}
\right)
\norm{q_{i_j}\alpha}
\right|,
\quad k=1,\dots,2m-1.
\]

The areas $A_1$ and $A_2$ depend on the integer $m$ and the subindex $i_j$. We avoid introducing this in the notation for convenience.
Denote the area of the region $A_1$ by $b_j^m=\area(A_1)$, then
\[
b_j^m = m \cdot \area(p_1) = \left |
\frac{y_j q_{i_j} + (-1)^{i_j+1}x_j\norm{q_{i_j}\alpha}}{2}
+
(-1)^{i_j+1} mq_{i_j}\norm{q_{i_j}\alpha} \right|.
\]

To estimate the values of $A_1$ for different $m$ and $j$, notice that
\[
b_j^m = |\eps_j +  (-1)^{i_j+1}m\alpha_{j}|.
\]
The value $\eps_j \to 0$ as $j \to \infty$ independently of $m$, 
\[
\alpha_j = q_{i_j}\norm{q_{i_j}\alpha} \in \left(\frac{1}{a_{i_j+1}+1},\frac{1}{a_{i_j+1}}\right)
\]
is irrational and $m$ is a positive integer assuming the values
\[
\left\{1,2,\cdots,\left\lfloor \frac{a_{i_j+1}}{2} \right\rfloor \right\}.
\]

\begin{claim*}

For every $b \in [0,1/2]$ and every $\delta>0$, for all sufficiently large $j$ there exists
\[
m \in \left\{1,\dots,\left\lfloor \frac{a_{i_j+1}}{2}\right\rfloor\right\}
\]
such that
\[
|b_j^m-b|<\delta.
\]
\end{claim*}
We apply the claim it to finish the proof of \Cref{lem:rel_times_specific_exchange} and finish with the proof of the claim at the end.

The claim implies that for all large $j$ the values of the area exchange
\[
h_j^m = |\area(A_1)-\area(A_2)| = |1-2b_j^m|
\]
become dense in $[0,1]$ as $m$ varies. Therefore, given any fixed $h \in [0,1]$, for all sufficiently large $j$ we can choose
\[
m_j \in \left\{1,\dots,\left\lfloor \frac{a_{i_j+1}}{2}\right\rfloor\right\}
\]
so that
\[
h_j^{m_j} \to h \quad \text{as } j \to \infty.
\]

Applying the affine map corresponding to $g_{t_j}$, we obtain two representations of $\Rel_{2m_j q_{i_j}} M$
\[
T \#_{F_j^{m_j}} T = T \#_{{F'}_j^{m_j}} T,
\]
where
\begin{equation}\label{eq:rep_on_fiber_rel_large}
\hol{T}{F_j^{m_j}} = \left(x_j + (-1)^{i_j+1} 2m_j q_{i_j},\, y_j\right)
\end{equation}
and
\begin{equation}\label{eq:rep_2_on_fiber}
\hol{T}{{F'}_j^{m_j}} = \left(x_j,\, y_j + (-1)^{i_j+1} 2m_j \norm{q_{i_j}\alpha}\right).
\end{equation}
The corresponding area exchange satisfies $h_j^{m_j} \to h$ as $j \to \infty$.
We obtained the sequence $s_j = 2m_jq_{i_j}$ such that
\[
\Rel_{s_j}M \longrightarrow M \quad \text{as }~j \to \infty,
\]
because the period coordinates of $M$ and $\Rel_{2m_jq_{i_j}}M$ inherited by $T$ are the same and we found representations as connected sums \cref{eq:rep_1_on_fiber,eq:rep_2_on_fiber} with slits that have the same $x-$coordinate and differ on the $y-$coordinate by  
\[
0 < 2m_j \norm{q_{i_j}\alpha} \le 
a_{i_j+1}\norm{q_{i_j}\alpha} 
< \frac{a_{i_j+1}}{q_{i_j+1}} 
\longrightarrow 0 \quad \text{as }
j\to \infty.
\]
\begin{proof}[Proof of the claim]
    Since
\[
\alpha_j \in \left(\frac{1}{a_{i_j+1}+1},\frac{1}{a_{i_j+1}}\right),
\]
the values
\[
\varepsilon_j + (-1)^{i_j+1} m\alpha_j,
\qquad
m=1,\dots,\left\lfloor \frac{a_{i_j+1}}{2}\right\rfloor,
\]
form an arithmetic progression with step size $\alpha_j \to 0$. Moreover,
\[
\left\lfloor \frac{a_{i_j+1}}{2}\right\rfloor \alpha_j \to \frac12,
\]
and $\varepsilon_j \to 0$ as $j \to \infty$. Hence the set of values
\[
\left\{b_j^m : 1 \le m \le \left\lfloor \frac{a_{i_j+1}}{2}\right\rfloor \right\}
\]
becomes dense in $[0,1/2]$ as $j \to \infty$.
\renewcommand\qedsymbol{$\triangle$}
\end{proof}

\end{proof}

We now deduce \Cref{lem:pick_up_fiber_with_rel} from the previous result.

\begin{proof}[Proof of \Cref{lem:pick_up_fiber_with_rel}] \label{proof:pick_up_fiber_with_rel}
Let $h \in [0,1]$ be fixed. Without loss of generality, assume that $T$ has area one and $M$ has area two. 

By \Cref{lem:rel_times_specific_exchange} and \Cref{thm:divergence_nue}, there exists a sequence $s_j \to \infty$ such that $\Rel_{s_j}M \to M$. For each $j$, $M_j = \Rel_{s_j}M$ admits markings
\[
T^1 \#_{F_j} T^2 = T^1 \#_{F'_j} T^2,
\]
while $M$ admits markings
\[
T^1 \#_{I_j} T^2,
\]
with
\[
\hol{M_j}{F_j} = \hol{M}{I_j} + (s_j,0)
\]
and
\begin{equation}\label{eq:slit_coordinates}
\norm{\hol{M}{I_j} - \hol{M_j}{F'_j}} \to 0.
\end{equation}

Let $h_j$ denote the area exchange associated to $F_j$ and $F'_j$, with $h_j \to h$ as $j \to \infty$.

Let $\beta \in \balT{M}$ be fixed. By \Cref{lem:balT_decomposition},
\[
\beta = \frac{a}{2}(\beta^+ - \beta^-),
\]
where $a>0$ and $\beta^+,\beta^- \in C^{+,erg}_M$ are distinct with $\beta^+ = \iota(\beta^-)$ and $L_M(\beta^\pm)=1$. Let $\mu^\pm$ be the corresponding ergodic invariant probability measures, with transverse measures $\nu^\pm$ and associated foliation cocycles $\beta^\pm$.

Let $\mu_j^+ = \Leb|_{A_j}$, where 
\[
A_j \subset T^1 \#_{I_j} T^2 \setminus (I_j \cup \iota(I_j))
\]
is a connected component. For simplicity, assume $A_j = T^1 \setminus (I_j \cup \iota(I_j))$.

Then $\mu_j^+$ is invariant under the flow in the direction of $I_j$. Let $\nu_j^+$ be the associated transverse measure and $\beta_j^+ = \beta_{\nu_j^+}$ the corresponding cocycle. Define $\mu_j^+$, $\nu_j^-$ and $\beta_j^-$ by replacing $A_j$ with $\iota(A_j)$.

By \Cref{thm:divergence_nue}, after passing to a subsequence we have
\[
\beta_j^\pm \to \beta^\pm.
\]

Let $B_j \subset T^1 \#_{F_j} T^2 \setminus (F_j \cup \iota(F_j))$ be a connected component, and set $\widehat{\mu}_j^+ = \Leb|_{B_j}$. For simplicity, assume that $B_j = T^1 \setminus (F_j \cup \iota(F_j))$.

For each $j$, the measure $\widehat{\mu}_j^+$ is invariant under the flow on $M_j$ in the direction of $F_j$. Define $\widehat{\mu}_j^- = \iota^*(\widehat{\mu}_j^+)$.
Let $\widehat{\nu}_j^+$ and $\widehat{\nu}_j^-$ be the corresponding transverse measures.

Denote by $R_j\beta^+, R_j\beta^- \in C^{+,erg}_{M_j}$ the corresponding foliation cocycles on $M_j$ satisfying
\[
\trem_{\frac{a}{2} R_j\beta^+} M_j = \Rel_{s_j} \trem_{\beta^+} M
\]
and
\[
\trem_{\frac{a}{2} R_j\beta^-} M_j = \Rel_{s_j} \trem_{\beta^-} M.
\]

Let $C_j \subset T^1 \#_{F'_j} T^2 \setminus (F'_j \cup \iota(F'_j))$ be a connected component. After replacing $C_j$ by $\iota(C_j)$ if necessary, we may assume that
\[
\widehat{\mu}_j^+(C_j) = \frac{1 + h_j}{2}
\quad 
\text{and}
\quad
\widehat{\mu}_j^+(\iota(C_j)) = \frac{1 - h_j}{2}.
\]

We represent the period coordinates of the marking of $M$ by
\[
\{\xi_k^i : i,k \in \{1,2\}\} \cup \{I_j\},
\]
where $\{\xi_k^i : k \in \{1,2\}\}$ is a basis of $H_1(T^i)$ for each $i \in \{1,2\}$ viewed as elements of relative homology $H_1(S,\Sigma)$. If $T$ is normalized as in \Cref{sec:geom_interpretation}, assume that
\[
\hol{T}{\xi_1^i} = (0,1)
\quad \text{and} \quad
\hol{T}{\xi_2^i} = (1,\alpha)
\]
for $i \in \{1,2\}$. To simplify notation, we write
\[
\{\xi_k^i : i,k \in \{1,2\}\} \cup \{F'_j\}
\]
for the period coordinates of the marking of $M_j$.

By definition of real Rel,
\[
\hol{M_j}{\xi_k^i} = \hol{M}{\xi_k^i}.
\]

By the tremor comparison homeomorphism,
\[
\hol{\trem_{\frac{a}{2}(R_j\beta^+ - R_j\beta^-)}M_j}{\xi_k^i}
= \hol{M}{\xi_k^i} + \left(\frac{a}{2}(R_j\beta^+ - R_j\beta^-)(\xi_k^i),0\right),
\]
and
\[
\hol{\trem_{\frac{a}{2}(R_j\beta^+ - R_j\beta^-)}M_j}{F'_j}
= \hol{M_j}{F'_j} + \left(\frac{a}{2}(R_j\beta^+ - R_j\beta^-)(F'_j),0\right).
\]
By the bounds and limits
\[
0 \le R_j\beta^\pm(F'_j) \le \holy{T}{F'_j} \to 0,
\qquad
0 \le \beta^\pm(I_j) \le \holy{T}{I_j} \to 0,
\]
together with \cref{eq:slit_coordinates}, it suffices to show that
\[
R_j\beta^+ - R_j\beta^- \longrightarrow h(\beta^+ - \beta^-)
\quad \text{as } j \to \infty,
\]
which implies
\[
\Rel_{s_j}\trem_\beta M \longrightarrow \trem_{h\beta}M
\quad \text{as } j \to \infty.
\]

The area exchange and the period coordinates of the marking $T^1 \#_{F'_j} T^2$ imply that
\[
R_j\beta^\pm(\xi_k^i) - \beta_{\widehat{\nu}_j^\pm}(\xi_k^i) \longrightarrow 0
\quad \text{for all } i,k \in \{1,2\}.
\]

The conclusion follows from the following claim.

\begin{claim*}
As $j \to \infty$,
\[
\widehat{\mu}_j^\pm|_{C_j} \xrightarrow{\mathrm{weak}-*} \frac{1 \pm h}{2}\Leb_{T^1},
\quad
\widehat{\mu}_j^\pm|_{\iota(C_j)} \xrightarrow{\mathrm{weak}-*} \frac{1 \mp h}{2}\Leb_{T^2}.
\]
\end{claim*}
We complete the proof and postpone the details of the claim to the end.

The claim implies that the foliation cocycles corresponding to the transverse measures $\widehat{\nu}_j^\pm$ satisfy
\[
\beta_{\widehat{\nu}_j^+} \longrightarrow \frac{1+h}{2}\beta^+ + \frac{1-h}{2}\beta^-
\]
and
\[
\beta_{\widehat{\nu}_j^-} \longrightarrow \frac{1-h}{2}\beta^+ + \frac{1+h}{2}\beta^-.
\]
Taking the difference, we obtain the desired limit
\[
R_j\beta^+ - R_j\beta^- \longrightarrow h(\beta^+ - \beta^-)
\quad \text{as } j \to \infty.
\]
\begin{proof}[Proof of the claim]
The argument follows \cite[Lemma~10.7]{ChaikaSmillieWeiss2026}. It suffices to show that
\[
\frac{2}{1+h_j}\,\widehat{\mu}_j^+|_{C_j} \xrightarrow{\mathrm{weak}-*} \Leb_{T^1},
\]
since $h_j \to h$ implies
\[
\widehat{\mu}_j^+|_{C_j} \xrightarrow{\mathrm{weak}-*} \frac{1+h}{2}\Leb_{T^1}.
\]
The remaining statements follow analogously.
    
The horizontal flow on $T^1$ is uniquely ergodic; in particular, $\Leb_{T^1}$ is the unique invariant probability measure on $T^1$.
Denote by $\Upsilon_j(x,t)$ the image of $x \in T^1$ under the straight-line flow in the direction of $F_j$ at time $t$. Similarly, denote by $\Upsilon(x,t)$ the image of $x$ under the horizontal flow at time $t$.
    The measure
\[
\frac{2}{1+h_j}\,\widehat{\mu}_j^+|_{C_j}
\]
is a convex combination of length measures supported on segments of the form
\[
\{\Upsilon_j(x,t) : t \in [0,S(j)]\}, \quad x \in F'_j,
\]
where $S(j)$ is the first return time to $F'_j$, independent of $x$. As $F_j$ and $F'_j$ become longer and increasingly horizontal, we have $S(j) \to \infty$.

    By unique ergodicity, for every continuous function $f$ on $T^1$ and every $\eps > 0$, there exists $S_0$ such that for all $S \ge S_0$,
\[
\left|
\frac{1}{S}\int_0^S f(\Upsilon(x,t)) \,\rmd t - \int f \,\rmd \Leb_{T^1}
\right| < \frac{\eps}{2},
\]
uniformly in $x \in T^1$.

By uniform continuity of $f$, for every fixed $S$ and all $j$ sufficiently large,
\[
\left|
\frac{1}{S}\int_0^S f(\Upsilon(x,t)) \,\rmd t
-
\frac{1}{S}\int_0^S f(\Upsilon_j(x,t)) \,\rmd t
\right| < \frac{\eps}{2}.
\]

By the triangle inequality, we obtain the desired convergence.\renewcommand\qedsymbol{$\triangle$}
\end{proof}
\end{proof}

\printbibliography
\end{document}